\documentclass[12pt]{article}
\usepackage{graphicx}
\newcommand{\bt}{\begin{tikzcd}}
\newcommand{\et}{\end{tikzcd}}
\usepackage[numbered,framed]{matlab-prettifier}
\usepackage{enumitem}
\usepackage{comment}
\usepackage{amsthm}
\usepackage{amsmath, amscd}
\usepackage{tgtermes}
\theoremstyle{definition}
\usepackage{array}
\makeatletter
\newcommand{\thickhline}{\noalign {\ifnum 0=`}\fi \hrule height 1pt \futurelet \reserved@a \@xhline}
\newcolumntype{"}{@{\hskip\tabcolsep\vrule width 1pt\hskip\tabcolsep}}
\makeatother
\usepackage{hyperref}
\usepackage{tikz-cd}
\usepackage{xurl}
\usepackage{float}
\usepackage{amssymb}
\usepackage{mathtools}
\usepackage{mathrsfs}
\usepackage{calligra}
\usepackage[left=3cm,right=3cm, top = 3cm, bottom = 3cm]{geometry}
\usepackage{bbm}

\newcommand{\M}{\mathcal{M}}

\newcommand{\C}{\mathbb{C}}
\newcommand{\D}{\Delta} 
 
\newcommand{\pr}{\mathbb{P}}
\newcommand{\F}{\mathcal{F}}
\newcommand{\X}{\mathcal{X}}

\newcommand{\Mct}{\M^{ct}}

\newcommand{\ul}{\underline} 
\newcommand{\ol}{\overline}

\newcommand{\Ocal}{\mathcal{O}}

\tikzset{labl/.style={anchor=south, rotate=-90, inner sep=.5mm}}
\newtheorem{theorem}{Theorem}[section]
\newtheorem{lemma}[theorem]{Lemma}
\newtheorem{proposition}[theorem]{Proposition}
\newtheorem{corollary}[theorem]{Corollary}
\newtheorem{definition}[theorem]{Definition}

\newtheorem{remark}[theorem]{Remark}

\usepackage{epigraph}
\usepackage{hyperref}
\usepackage{appendix}
\usepackage{caption}
\usepackage{mathtools}

\usepackage{thmtools}
\usepackage{thm-restate}

\newcommand{\thistheoremname}{}
\newtheorem*{genericthm*}{\thistheoremname}
\newenvironment{namedtheorem*}[1]
  {\renewcommand{\thistheoremname}{#1}
   \begin{genericthm*}}
  {\end{genericthm*}}

\title{A nonvanishing zero-cycle on the $n$-fold product of a very general curve}
\author{Lycka Drakengren}
\date{}

\begin{document}

\maketitle

\begin{abstract}
    We exhibit a $0$-cycle in the tautological ring $R^*(C^n)$ for $n\geq 2$ that vanishes under the cycle class map as well as under any projection map to $n-1$ factors, but is nonzero in $R^*(C^n)$ for a very general curve $C$ of genus at least $2n$. The proof of nonvanishing is based on a method used by Yin in the case $n=2$.
\end{abstract}

\tableofcontents

\section{Introduction}

For a smooth complex\footnote{We will consider varieties over $\mathbb{C}$ and take Chow rings and cohomology rings with $\mathbb{Q}$-coefficients unless otherwise stated.} projective curve $C$, the tautological ring $R^*(C^n)\subset \mathrm{CH}^*(C^n)$ is naturally linked to the study of cycles on the moduli space of curves $\ol{\M}_{g,n}$, see \cite{PP21}. Let $\D_{i,j}\in \mathrm{CH}^*(C^n)$ for $1\leq i\neq j\leq n$ denote the class of the $(i,j)$-diagonal. For $1\leq i \leq n$, let $p_i$ be the pullback of $p = K_C/(2g-2)$ under the projection map $\pi_i$ to the $i^{th}$ factor of $C^n$.

\begin{definition}
    The tautological ring $R^*(C^n)\subset \mathrm{CH}^*(C^n)$ is generated by the divisors $\D_{i,j}$ and $p_i$.
\end{definition}

For the ring $RH^*(C^n)\subset H^{2*}(C^n)$ with the same generators in cohomology, all the relations are known and will be presented in Section \ref{cohomology}. Some relations are also known to hold in $R^*(C^n)$, see Section \ref{chow}. Tavakol \cite{T18} determined the relations in the tautological ring $R^*(C^n)$ for hyperelliptic curves $C$.

Examples of cycles that are nonzero in $R^*(C^n)$ for a very general curve $C$ but zero in $RH^*(C^n)$ are the Faber-Pandharipande (FP-) cycle\footnote{The usual convention for the FP-cycle is to write it as $K_C\times K_C - (2g-2)K_{\Delta_{1,2}}$. This yields a scalar multiple of our definition.} $$Z_2 \coloneq p_1\D_{1,2} - p_1p_2\in R^2(C^2)$$ for $g\geq 2$ and the Gross-Schoen (GS-) cycle  
$$\Delta_{1,2,3} - \Delta_{1,2}p_3 - \Delta_{1,3}p_2 - \Delta_{2,3}p_1 + p_1p_2 + p_1p_3 + p_2p_3 \in R^2(C^3)$$
for $g\geq 3$, where $\Delta_{1,2,3} = \Delta_{1,2}\Delta_{1,3}$ denotes the class of the $(1,2,3)$-diagonal in $C^3$ (see \cite{GS95}). The nonvanishing of the FP-cycle was first proven by Green-Griffiths in \cite{GG03} by studying its infinitesimal invariant. Later, Yin \cite{Y15} provided a different proof by obtaining the FP-cycle as a pullback from the Jacobian and using a degeneration argument. The nonvanishing of the GS-cycle was deduced in \cite{Z08} by relating it to the Ceresa cycle, proven by Ceresa \cite{C83} to be nontrivial for a general curve of genus $g\geq 3$.

We will generalize the FP-cycle to cycles $Z_n \in R^n(C^n)$ for $n\geq 2$, which vanish in cohomology but are nonzero in $R^*(C^n)$ for very general $C$ of genus $g\geq 2n$. These cycles are invariant under permutations of the factors of $C^n$, and they vanish under any projection map to $n-1$ factors. Let $\mathbf{n}$ denote the set $\{1,\dots,n\}$. For $\emptyset \neq I\subset \mathbf{n}$, let $\D_I$ denote the class of the $I^{th}$ diagonal $$\{(x_1,\dots,x_n)\in C^n\vert x_i=x_j \hspace{2pt}\forall\hspace{2pt} i,j \in I \}.$$ We also use $\D_I$ to denote the $I$-th diagonal map $C\times \prod_{j\notin I} C \to C^n$ that satisfies \begin{center}
    $\pi_i(z,(z_j)_{j\notin I}) = z$ for $i\in I$ and $\pi_i((z,(z_j)_{j\notin I}) = z_i$ for $i\notin I$,\end{center} where the $\pi_i$ are projection maps. Denote by $p_I \D_I$ the cycle ${\D_I}_*(p)$,  which equals $p_i\D_I$ for any choice of $i\in I$. For $n\geq 2$, using the convention $p_{\emptyset}\Delta_{\emptyset} = 1$ for $I=\emptyset$, we define the cycle $$Z_n = \sum_{k=0}^n\sum_{I\subset \mathbf{n},\vert I \vert =k} (-1)^{k}p_I\D_I\prod_{j\notin I}p_j.$$

For example, $Z_2 = p_1\D_{1,2}-p_1p_2$ is the FP-cycle, and $$Z_3 = -p_1\D_{\{1,2,3\}} + p_1p_2\D_{2,3}+ p_1p_2\D_{1,3} + p_1p_3\D_{1,2} - 2p_1p_2p_3.$$

 The cycle $Z_n$ is related to the modified diagonal cycle 
 $$M_n = \sum_{k=1}^n\sum_{I\subset \mathbf{n},\vert I \vert =k} (-1)^{n-k}\D_I\prod_{j\notin I}p_j$$ defined by Gross-Schoen in \cite{GS95}. Indeed, we can obtain $Z_n$ from $M_n$ by replacing $\Delta_I$ by $p_I\Delta_I$ for $|I|\geq 1$, adding a term $(-1)^n\prod_{i=1}^{n}p_i$ and multiplying everything by $(-1)^n$. The modified diagonal cycles have also been studied by e.g. Moonen-Yin \cite{MY16}, Schnidman-Sweeting \cite{SS26}, and Voisin \cite{V15}.
 
 The cycle $Z_n$ is symmetric and satisfies the following vanishing:

\begin{proposition}\label{projvan}
    The cycle $Z_n$ vanishes under the cycle class map and under the projections to any set of $n-1$ factors of $C^n$.
\end{proposition}

Generalizing methods by Yin \cite{Y15}, we prove the following theorem:

\begin{theorem}\label{mainthm}
    For $n\geq 2$, the cycles $Z_n\in R^n(C^n)$ are nonzero for very general curves $C$ of genus $g \geq 2n$.
\end{theorem}

The \textit{Jacobian} $J$ of a smooth curve $C$ of genus $g$ parametrizes line bundles of degree zero on $C$. The Jacobian is a principally polarized abelian variety of dimension $g$, with polarization given by the theta divisor (see (\ref{theta})).

To prove Theorem \ref{mainthm}, we first exhibit $Z_n$ as the pullback of a cycle $W_n$ on the Jacobian $J$ of $C$ under the map $\phi_n = m\circ \iota^n \colon C^n \to J$, where $\iota$ is the Abel-Jacobi map $$C \hookrightarrow J, \hspace{2pt} x \mapsto \Ocal_C(x-x_0)$$ 
for a fixed point $x_0\in C$, and $m$ is the multiplication map $J^n \to J$. To define the cycle $W_n$, we introduce the tautological ring of $R^*(J)\subset \mathrm{CH}^*(J)$, which is dependent on the choice of base point $x_0 \in C$ defining the Abel-Jacobi map. The tautological ring of Jacobians was defined by Beauville in \cite{B02}.

Since $J$ is a principally polarized abelian variety, the Chow ring of $J$ admits extra structures such as the Fourier transform, the Pontryagin product and the Beauville decomposition. We follow \cite{B02} for the definitions and properties of these structures.

\begin{definition}
    For an abelian variety $X$ of dimension $g$, the \textit{Beauville decomposition} of $\mathrm{CH}^*(X)$ is the decomposition
    $$\mathrm{CH}^*(X) = \bigoplus_{k\geq 0,i\in \mathbb{Z}} \mathrm{CH}^k_{(i)}(X)$$ into bigraded parts satisfying $[n]^*x = n^{2i-k}x$ and $[n]_*x = n^{2g-2i+k}x$ for $x\in \mathrm{CH}^k_{(i)}(X)$ and $n\in \mathbb{Z}$, where $[n]\colon X \to X$ denotes multiplication by $n$.
\end{definition}

For $x\in \mathrm{CH}^k(X)$, we denote by $x_{(i)}$ the projection of $x$ to $\mathrm{CH}^k_{(i)}(X)$ with respect to the Beauville decomposition. In particular, letting $[C]\coloneq [\iota(C)]\in \mathrm{CH}^{(g-1)}(J)$, we will consider the cycles $[C]_{(i)}\in \mathrm{CH}^{(g-1)}_{(i)}(J)$.

The \textit{Pontryagin product} $\star$ on $\mathrm{CH}(X)$ is defined via $$\alpha \star \beta = m_*(\pi_1^*\alpha \cdot \pi_2^*\beta)$$ for $\alpha,\beta \in \mathrm{CH}^*(X)$, where $\pi_1,\pi_2$ are the projections to the first and second factors of $X\times X$. We have the following compatibilities of the Pontryagin and intersection products with the Beauville decomposition:
$$\star \colon \mathrm{CH}^k_{(i)}(X)\times \mathrm{CH}^{k'}_{(i')}(X) \to \mathrm{CH}^{k+k'-g}_{(i+i')}(X)$$
$$\cdot\hspace{2pt} \colon \mathrm{CH}^k_{(i)}(X)\times \mathrm{CH}^{k'}_{(i')}(X) \to \mathrm{CH}^{k+k'}_{(i+i')}(X)$$ 

Let $\mathcal{P}$ be the Poincaré line bundle on $J\times J$. Let $\theta\in \mathrm{CH}^1_{(0)}(J)$ denote the class of the theta divisor 
\begin{equation}\label{theta}
\Theta = \phi_{g-1}(C^{g-1})\subset J.
\end{equation}
Denoting $l = m^*\theta-\pi_1^*\theta - \pi_2^*\theta$, we have $c_1(\mathcal{P})= l$ (see \cite[(2.2)]{Y14}). The \textit{Fourier transform} $\mathcal{F}\colon \mathrm{CH}(J) \to \mathrm{CH}(J)$ is defined by$$\mathcal{F}\colon \mathrm{CH}^k_{(i)}(J) \to \mathrm{CH}^{g-k+i}_{(i)}(J)$$ $$\alpha \mapsto \pi_{2*}(\pi_1^*(\alpha)\cdot e^{l}).$$ The Fourier transform satisfies the compatibility $$\mathcal{F}(x\star y) = \mathcal{F}(x)\cdot \mathcal{F}(y).$$

We are now ready to define the tautological ring of $J$.

\begin{definition}
    The \textit{tautological ring} $R^*(J)$ of $J$ is the subring of $\mathrm{CH}^*(J)$ generated by the elements 
    $$p_i = \mathcal{F}([C]_{(i-1)})\in \mathrm{CH}^{i}_{(i-1)}(J) \text{ for } 1\leq i \leq g$$
    $$q_i = \mathcal{F}(\theta \cdot [C]_{(i)})\in \mathrm{CH}^{i}_{(i)}(J) \text{ for } 0\leq i< g.$$
\end{definition}

The Beauville decomposition descends to the tautological ring (see \cite{B02}):
$$R^*(J) = \bigoplus_{k,i} R^k_{(i)}(J).$$

We will obtain the cycle $Z_n$ as the pullback of an explicit cycle in $R^n_{(n)}(J)$.

\begin{proposition}\label{pullback}
    We have $Z_n = \phi_n^*W_n$ where $$W_n = \sum_{k=1}^n\frac{(-1)^kq_kq_1^{n-k}}{(n-k)!(g-1)^{n-k+1}} + \frac{q_1^n}{n!(g-1)^n} \in R^n_{(n)}(J).$$
\end{proposition}

\begin{remark}
    While the tautological ring $R^*(J)$ depends on the choice of base point $x_0$, the pullback $\phi_n^*W_n$ is independent of this choice by Proposition \ref{pullback}.
\end{remark}

We proceed by showing that $$Z_n \neq 0 \in R^*(C^n) \iff W_n \neq 0 \in R^*(J)$$ by extracting $W_n$ from a component of the Beauville decomposition of $\mathcal{F}(\phi_{n*}Z_n)$. More precisely, we will prove:

\begin{proposition}\label{pushf}
    We have $\mathcal{F}(\phi_{n*}Z_n)_{(n)} = n!W_n$.
\end{proposition}

To show the nonvanishing of $W_n$ for a very general curve of genus $g\geq 2n$, we study the cycle $W_n$ in families. A lemma by Fakhruddin (\cite[Lemma 4.1]{F96}, Lemma \ref{fakh} in this paper) allows us to degenerate to certain families of nodal curves and study the nonvanishing there.

The proof of Theorem \ref{mainthm} is given in Section \ref{nonvan}. As an application, we settle the relations in $R^2(C^n)$ and $R^3(C^3)$ for a very general curve $C$ of genus $g\geq 6$ in Section \ref{co23}. Let $E_{i,j} = \D_{i,j}-p_i-p_j$. We obtain:

\begin{proposition}\label{23rel} For a very general curve $C$ of genus $g\geq 6$, the relations in $R^2(C^n)$ are generated by $p_i^2 = 0$ for $1\leq i \leq n$, $E_{i,j}^2 = (-2g-2)E_{i,j}p_i - 2gp_ip_j$ and  $E_{i,j}p_i = E_{i,j}p_j$ for $1\leq i < j \leq n$, and $$E_{i,j}E_{j,k} = E_{i,j}E_{i,k}+E_{i,k}(p_i+p_j)-(p_i+p_j)E_{j,k}$$ for $1\leq i,j,k\leq n$ distinct with $i<j,k$. The relations in $R^3(C^3)$ are the degree $3$ terms in the ideal of  $\C[\{{p_i}\}_{1\leq i \leq 3},\{{E_{i,j}}\}_{1\leq i<j \leq 3}\}]$ generated by the above relations for $n=3$.
\end{proposition}

In Section \ref{n4}, we discuss nonvanishing results in $R^4(C^4)$ and give ideas for investigating the remaining relations. For this purpose, we include a discussion of infinitesimal invariants, defined by Griffiths in \cite{G83} and generalized by Voisin in \cite{V94}. In particular, we use infinitesimal invariants to prove the following result:

\begin{theorem}\label{prodfps}
    The cycle $\pi_{1,2}^*Z_2 \cdot \pi_{3,4}^*Z_2$ in $R^4(C^4)$ is nonvanishing for a very general curve $C$ of genus $g\geq 8$, where $\pi_{1,2}$, $\pi_{3,4}$ are the projection maps to the first resp. second two factors of $C^4$.
\end{theorem}

\subsection*{Acknowledgements}
The idea to study relations in the tautological rings $R^*(C^n)$ and $R^*(J)$ came to me after having received recommendations from Rahul Pandharipande and Matteo Verni for interesting articles to read, namely Verni \cite{Ve26}, Voisin \cite{V26}, and Yin \cite{Y15}. When I visited Stockholm last November, Dan Petersen generously offered his time to discuss currently known relations in $R^*(C^n)$ and related questions. I also thank Lars Wüste-Schmülling for his interest in discussing cycles on Jacobians during the same visit. Furthermore, I would like to thank Matteo Verni and Claire Voisin for sharing their insights about infinitesimal invariants, which I believe will be useful for the continued exploration of this topic. Finally, I thank Aitor Iribar López and Rahul Pandharipande for their constructive comments. There was no use of artificial intelligence for the research or writing of this article. My research was funded by the grant SNF-200020-219369.

\section{Relations in cohomology}\label{cohomology}
We describe the relations in $RH^*(C^n)$ for any smooth curve $C$ of genus $g$. To simplify calculations, we will use the generators $E_{i,j} = \D_{i,j}-p_i-p_j$ for $1\leq i\neq j \leq n$ and $p_i$ for $1\leq i \leq n$ for the tautological ring.

\begin{proposition}\label{cohrel}
We have the following generating relations among the generators $E_{i,j}$ and $p_i$ in $RH^*(C^n)$:
$$p_i^2 = 0,\hspace{5pt} p_iE_{i,j} = 0,\hspace{5pt} E_{i,j}^2 = -2gp_ip_j,\hspace{5pt} E_{i,j}E_{j,k} = p_jE_{i,k}$$
and for $m=g+1$, $n\geq 2m$ and any set of indices $\{j_1\dots,j_{2m}\}\subset \mathbf{n}$, denoting $P_{2m}$ the set of pairings of the elements of the set $\{j_1,\dots,j_{2m}\}$, we have $$\sum_{\{\{i_1,i_2\},\dots,\{i_{2m-1},i_{2m}\}\}\in P_{2m}} E_{i_1,i_2}\cdots E_{i_{2m-1},i_{2m}} = 0.$$
\end{proposition}

To establish these relations, we will make use of the Poincaré duality of $RH^*(C^n)$ (see \cite[Remark 4.4]{PT12}). The first three types of relations in $RH^*(C^n)$ are rather straightforward to prove. We will show that the remaining relations can be obtained by considering relations between elements of the form $E_{i_1,i_2}\cdots E_{i_{2m-1},i_{2m}}$ in $RH^m(C^{2m})$ for $i_1,\dots, i_{2m}$ distinct and $2m\leq n$. The vector space in $\mathbb{C}[(x_{i,j})_{1\leq i < j \leq 2m}]$ spanned by monomials of the form $x_{i_1,i_2}\cdots x_{i_{2m-1},i_{2m}}$ carries an action of the symmetric group $S_{2m}$, letting $x_{i,j} := x_{j,i}$ for $i< j$. To describe the relations between these monomials when substituting $x_{i,j}$ for $E_{i,j}$, we will use terminology and results from Hanlon-Wales \cite{HW89}. The argument will closely follow that of \cite[Proof of Lemma 4.4]{T11} and of \cite[Example 6.3]{T14}. The results we need are described using representations of the symmetric group. We first recall some facts about the representation theory of $S_n$ from \cite[\S 4]{FH91}. Next, we review the notation and results of $\cite{HW89}$ that will be used here. Finally, we use these results to find the remaining relations in $RH^*(C^n)$.

\subsection{Irreducible representations of the symmetric group}

For a partition $\lambda$ of $n$, form the associated Young diagram and number the boxes consecutively from $1$ to $n$, starting with the first row from left to right and proceeding with the rows from top to bottom. A Young diagram where the boxes are labelled from $1$ to $n$ is referred to as a \textit{tableau}. Let $P_{\lambda}$ be the subgroup of elements in $S_n$ preserving the rows of the given tableau (not necessarily pointwise). Similarly, let $Q_{\lambda}$ be the subgroup consisting of elements preserving each column. Let $\mathbb{C}[S_n]$ be the group algebra of the symmetric group $S_n$, generated by elements $e_{\sigma}$ for $\sigma\in S_n$. Form the elements $a_{\lambda} = \sum_{\sigma\in P_{\lambda}}e_{\sigma}$ and $b_{\lambda} = \sum_{\sigma\in Q_{\lambda}} \text{sgn}(\sigma)e_{\sigma}$. Let $c_{\lambda} = a_{\lambda}b_{\lambda}$ and $c'_{\lambda} = b_{\lambda}a_{\lambda}$. The following theorem classifies the irreducible representations of the symmetric group (see \cite[Theorem 4.3]{FH91}).

\begin{theorem}
    For each partition $\lambda$ of $n$, the right ideal $\mathbb{C}[S_n]c_{\lambda}$ is an irreducible representation $V_{\lambda}$ of $S_n$. Moreover, all irreducible representations of $S_n$ arise this way for a unique $\lambda$.
\end{theorem}

\begin{remark}\label{switch}
    We have $\mathbb{C}[S_n]c_{\lambda} \cong \mathbb{C}[S_n]c'_{\lambda}$ by \cite[Exercise 4.4]{FH91}.
\end{remark}

\subsection{The kernel of a pairing between 1-factors}\label{ker}

The terminology in this section stems from \cite{HW89}. 

\begin{definition}\label{1fac}
    A \textit{1-factor} on $2m$ points is a graph consisting of $2m$ points, and $m$ edges with no common endpoints.
\end{definition}

Form a vector space $V_{2m}$ with elements being formal $\mathbb{C}$-linear combinations of $1$-factors on $2m$ points. Let $\langle,\rangle$ be a pairing on $V_{2m}$ defined by $\langle\delta_1,\delta_2\rangle = (-2g)^{\gamma(\delta_1,\delta_2)}$ for $1$-factors $\delta_1,\delta_2$, where $\gamma(\delta_1,\delta_2)$ is the number of connected components of the union of graphs $\delta_1 \cup \delta_2$. To describe the kernel of this pairing, we will consider the decomposition of $V_{2m}$ into irreducible representations of the symmetric group $S_{2m}$. Note that $S_{2m}$ acts on $V_{2m}$ by permuting the edges: If vertices $i,j$ are joined by an edge in the $1$-factor $\delta$, then $\sigma(i),\sigma(j)$ are joined by an edge in $\sigma(\delta)$.

For a Young diagram $D_\lambda$ associated to a partition $\lambda$ of $2m$ into even parts, label the block in the position $(i,2i)$ by the integer $(2j-i-1)$. An integer $k$ is said to \textit{lie in $D_{\lambda}$} if $k$ appears among the labels of the blocks of $\D_{\lambda}$. The following result of Hanlon-Wales describes the kernel of the pairing $\langle,\rangle$ (\cite[Theorem 3.1]{HW89}).

\begin{theorem}\label{thmker}
    The kernel $\{v\in V\vert \langle v, .\rangle = 0$ \} consists of the subrepresentations $V_{\lambda}$ of $V_{2m}$, where $\lambda$ is a partition of $2m$, such that $2g$ lies in the Young diagram $D_{\lambda}$.
\end{theorem}

\begin{corollary}
    The irreducible representations $V_{\lambda}$ in the kernel of $\langle,\rangle$ are those for which $2g$ lies in in the first row of $D_{\lambda}$.
\end{corollary}

\subsection{Proof of Proposition \ref{cohrel}}

\begin{proof}[Proof of Proposition \ref{cohrel}] Looking at the Künneth decomposition of $H^2(C^n)$, we see that there are no linear relations between the divisors $E_{i,j}$ and  $p_i$. That $p_i^2 = 0$ follows since $p^2 = 0$ on $C$. The relation $p_iE_{i,j} = 0$ holds since $p_i\D_{i,j}$ and $p_ip_j$ are $0$-cycles in $C^2$ of the same degree. The relation $E_{i,j}^2 = -2gp_ip_j$ follows from the self-intersection of $\D_{i,j}$ being $${\D_{i,j}}_*c_1(N_{\D_{i,j}/C^n}) = {\D_{i,j}}_*c_1(T\D_{i,j}) = -{\D_{i,j}}_*c_1(K_C) = -(2g-2)p_i\D_{i,j} = -(2g-2)p_ip_j,$$ so that $E_{i,j}^2 = \D_{i,j}^2 - 2p_ip_j = -2gp_ip_j$. 
    
The relation $E_{i,j}E_{j,k} = p_jE_{i,k}$ is shown using Poincaré duality, using that $$\alpha (E_{i,j}E_{j,k} - p_jE_{i,k}) = 0$$ in $C^3$ for $\alpha = p_i, p_j, p_k, E_{i,j}, E_{i,k}$ and $E_{j,k}$ using the previous relations and looking at degrees of $0$-cycles. For instance, the case $\alpha =  E_{i,k}$ gives vanishing from $$E_{i,k}(E_{i,j}E_{j,k} - p_jE_{i,k}) = (\D_{i,k}-p_i-p_k)(\D_{i,j}-p_i-p_j)(\D_{j,k}-p_j-p_k) +2gp_ip_jp_k=$$
$$= \D_{i,k}^2\D_{i,j}- 2(p_i+p_j+p_k)\D_{\{i,j,k\}} + p_k(p_i+p_j)\D_{i,j} $$
$$+ p_i(p_j+p_k)\D_{j,k} + p_j(p_i+p_k)\D_{i,k}+  (2g-2)p_ip_jp_k = $$
$$-(2g-2)p_ip_k\D_{i,j} + (\text{$0$-cycle of degree $2g-2$}) = 0.$$

We will now describe how to obtain the remaining relations (see \cite[Example 6.3]{T18} for essentially the same argument). We first show why it is enough to consider relations in the variables $E_{i,j}$. Let $R\in RH^m(C^n)$ be a relation for $2\leq m \leq n$. By the previous relations, we can assume that no term contains the same index twice. Pushing $R$ down under the map $\hat{\pi}_1$ forgetting the $1^{st}$ factor, only the sum of terms $R_1$ of $R$ containing $p_1$ will survive, where $R_1 = p_1\hat{\pi}_1^*\hat{\pi}_{1*}R$. Thus, we need $\hat{\pi}_1^*\hat{\pi}_{1*}R = 0$, and hence $R_1 = p_1R_1'$ for a relation $R_1'$ in codimension $m-1$. By induction on $m$, and by removing $R_1$ and proceeding with terms containing $p_2$ and so on, we can assume that $R$ has no term containing $p_i$ for $1\leq i \leq n$.
    
Next, we show why it suffices to consider relations that come from $RH^m(C^{2m})$ for $2m\leq n$. Assume that we have a relation $R\in RH^m(C^n)$ where $m<n/2.$ Since we can assume that $R$ contains no $p_i$ and no repeated indices, any term of $R$ will use precisely $2m$ indices. If we take a given set of $2m$ factors $C^{2m}$ of $C^n$ indexed by the set $I$, multiplying $R$ by $\prod_{i\in \mathbf{n}\backslash I} p_i$ and pushing down to $C^{2m}$, only the terms of $R$ involving indices in $I$ will survive. These can again be pulled back to $C^n$ via the projection map to recover them as summands of $R$. Thus, $R$ can be obtained by summing relations coming from sets of $2m$ factors of $C^n$.
    
If instead $m>n/2$, using the previous relations, it is not possible to find a relation $R\in RH^m(C^{n})$ such that the terms of $R$ contain no $p_i$ and no repeated indices. Thus, all relations in $RH^m(C^n)$ come from relations in $RH^k(C^n)$ for $k\leq n/2$ and hence from relations in $RH^r(C^{2r})$ for $2r\leq n$.

Letting instead $R\in RH^m(C^{2m})$ be a relation, we can in the same way assume that there are no terms containing any of the $p_i$. In this way, we only need to consider relations among terms of the form $E_{i_1,i_2}\cdots E_{i_{2m-1},i_{2m}}$ where $\{\{i_1,i_2\},\dots,\{i_{2m-1},i_{2m}\}\}\in P_{2m}$. Such a term can be associated a \textit{1-factor} on $2m$ points as in Definition \ref{1fac}. The association of a term $E_{i_1,i_2}\cdots E_{i_{2m-1},i_{2m}}$ to a $1$-factor is given by adjoining the vertices indexed by $i_{2k-1},i_{2k}$ by an edge for $1\leq k \leq m$.

The intersection pairing of two terms $R_1$ and $R_2$ in $RH^m(C^{2m})$ takes values in $\mathbb{Q}$ via the map $$RH^m(C^{2m}) \times RH^m(C^{2m}) \to RH^{2m}(C^{2m})\cong \mathbb{Q}\prod_{1\leq i \leq 2m}p_i.$$ Identifying $R_1$ and $R_2$ as $1$-factors, the intersection pairing translates to the pairing $\langle,\rangle$ of Section \ref{ker}. By Poincaré duality, the relations $R\in RH^m(C^{2m})$ consisting of terms $$E_{i_1,i_2}\cdots E_{i_{2m-1},i_{2m}}$$ will be precisely the elements in the kernel of this pairing. By Theorem \ref{thmker}, the kernel corresponds to irreducible subrepresentations $V_\lambda$ of $V_{2m}$, where $\lambda$ is a partition of $2m$ into even parts, such that the number $2g$ lies in the first row of the Young diagram $D_{\lambda}$ (see Section \ref{ker}) Moreover, these representations occur with multiplicity $1$. For $2g$ to lie in $\D_{\lambda}$, we need $2m\geq 2(g+1)$. Let $\delta_0$ be the $1$-factor corresponding to the element $E_{1,2}\cdots E_{2m-1,2m}$. By \cite[\S 4.2]{HW89}, the subspace $V_{\lambda}$ corresponds to the subspace $\mathbb{C}[S_{2m}]c_{\lambda}\delta_0$ of $V_{2m}$. Equivalently, by Remark \ref{switch}, it corresponds to the subspace $\mathbb{C}[S_{2m}]c'_{\lambda}\delta_0$. For $m= g+1$ and $\lambda$ is the trivial partition $\{2m\}$, this yields the relation stated in the proposition (and there are no other possible relations). For $m> g+1$, any partition $\lambda$ such that $2g$ lies in $D_{\lambda}$ will have $D_{\lambda}$ containing the Young diagram of the trivial partition of $2(g+1)$. For instance, if $\lambda$ is the trivial partition of $2m$, the element $c_{\lambda}\delta_0 = c'_{\lambda}\delta_0$, viewed as an element of $\mathbb{C}[(x_{i,j})_{1\leq i < j \leq 2m}]$ via $\delta_0 = x_{1,2}\cdots x_{2m-1,2m}$, lies in the ideal generated by elements of the form $$\sum_{\sigma \in S_{2(g+1)}}x_{\sigma(i_1),\sigma(i_2)}\cdots x_{\sigma(i_{2g}),\sigma(i_{2(g+1)})}.$$ Moreover, for $m> g+1$ and any partition $\lambda$ with Young diagram containing $2g$, let $2k$ be the number of elements of the first row, where $k\geq g+1$. The element $c'_{\lambda}\delta_0$ will lie in the ideal generated by elements of the form $$\sum_{\sigma \in S_{2k}}x_{\sigma(i_1),\sigma(i_2)}\cdots x_{\sigma(i_{2k-1}),\sigma(i_{2k})}.$$ Indeed, the element $a_{\lambda}\delta_0$ lies in this ideal, and hence $\tau a_{\lambda}\delta_0$ does too for any permutation $\tau\in S_{2m}$. This implies that $c'_\lambda\delta_0$ is a sum of terms in the ideal and hence lies in the ideal itself. In conclusion, a relation in $V_\lambda$ will lie in the ideal of relations generated by relations coming from $RH^{g+1}(C^{2g+2})$ for choices of $2g+2$ factors of $C^{2m}$, which completes the proof.\end{proof}

\begin{remark}\label{wedgevan}
   To see that the relation $$R \coloneq \sum_{\{\{i_1,i_2\},\dots,\{i_{2m-1},i_{2m}\}\}\in P_{2m}} E_{i_1,i_2}\cdots E_{i_{2m-1},i_{2m}} = 0$$ holds in cohomology for $m=g+1$ and $n= 2m$ (a similar argument works for $n\geq 2m$), we look at the action of $S_n$ on the Künneth decomposition of $H^m(C^{2m})$. Note that the cycle $R$ lands in $H^1(C)^{\otimes 2m}$. Since a transposition $t \colon C\times C\to C\times C$ maps a cycle $$\alpha \otimes \beta = \alpha \cup \beta \in H^1(C)\otimes H^1(C)$$ to $$t^*\alpha \cup t^*\beta =  (1\otimes \alpha) \cup (\beta \otimes 1) = -(\beta\otimes 1)\cup (1\otimes \alpha) = -\beta \cup \alpha,$$ the cycles in $H^1(C)^{\otimes 2m}$ that are invariant under permuting the factors of $C^n$ will lie in $H^1(C)^{\wedge n}$. Since $\text{dim}(H^1(C))= 2g$ and $n>2g$, this wedge product vanishes, showing that $R = 0$. 
\end{remark}

\section{Relations in Chow}\label{chow}
We do not have a complete description of the relations in $R^*(C^n)$ for a very general curve $C$. However, some relations are known, and one can ask whether these generate all relations. The known relations are given in the following proposition.

\begin{proposition}\label{chowrel}
    The following relations hold in $R^*(C^n)$ for $i,j,k\in \{1,\dots,n\}$ distinct: $$p_i^2 = 0, E_{i,j}^2 = (-2g-2)E_{i,j}p_i - 2gp_ip_j, E_{i,j}p_i = E_{i,j}p_j,$$  $$E_{i,j}E_{j,k} = E_{i,j}E_{i,k}+E_{i,k}(p_i+p_j)-(p_i+p_j)E_{j,k}$$
   and for $m=g+1$, $n\geq 2m$ and any set of indices $\{j_1\dots,j_{2m}\}\subset \mathbf{n}$, denoting $P_{2m}$ the set of pairings of the elements of the set $\{j_1,\dots,j_{2m}\}$, we have $$\sum_{\{\{i_1,i_2\},\dots,\{i_{2m-1},i_{2m}\}\}\in P_{2m}} E_{i_1,i_2}\cdots E_{i_{2m-1},i_{2m}} = 0.$$
\end{proposition}

The proof that the last relation holds in Chow was communicated to me by Dan Petersen. The argument is similar to that given in Remark \ref{wedgevan}, except that we now work with motives. For an introduction to Chow motives, see \cite[\S 2]{PTY21}. We will summarize the results we need here.

\subsection{Chow motives}
Let $X$, $Y$ be smooth projective varieties over $\mathbb{C}$, where $X$ has dimension $d$. The space of \textit{correspondences} between $X$ and $Y$ is defined as $$\text{Corr}^*(X,Y) = \mathrm{CH}^{d+*}(X\times Y).$$ The composition $q\circ p$ of correspondences $p\in \text{Corr}(X,Y)$ and $q\in \text{Corr}(Y,Z)$ is given by the element $\pi_{1,3*}(\pi_{1,2}^*p\cdot \pi_{2,3}^*q)\in \text{Corr}(X,Z)$, where $\pi_{i,j}$ denotes the projection map to the two factors of $X\times Y \times Z$ indexed by $i,j$.

A \textit{Chow motive} $(X,p,n)$ over $\mathbb{C}$ consists of a smooth projective complex variety $X$, a correspondence $p\in \text{Corr}^0(X,X)$ satisfying $p\circ p = p$, and an integer $n$. The integer $n$ plays a role in the description of morphisms between motives. The \textit{motive of} $X$, denoted $h(X)$, is defined to be the motive $(X,\text{id},0)$. Define the product of motives $(X,p,n)\otimes (Y,q,m)$ to be the motive $(X\times Y, p \times q, n+m)$. It follows that $h(X\times Y) = h(X)\otimes h(Y)$.

By \cite[Lemma 2.3]{PTY21}, we can decompose the motive of a curve $C$ as $$h(C) = h^0(C) \oplus h^1(C) \oplus h^2(C),$$ where $h^0(C) = (C,p \times [C],0)$, $h^1(C) = (C, \text{id}-p \times [C]-[C] \times p,0)$ and $h^2(C) = (C,C\times p, 0).$

Let the Chow group of a point $\text{Spec}(\mathbb{C})$ with coefficients in a motive $M = (X,p,n)$ be $\mathrm{CH}^k(\text{Spec}(\mathbb{C}), M) = p\circ \mathrm{CH}^{k+n}(X)$, as defined by Petersen, Tavakol and Yin in \cite{PTY21}. In particular, we have $\mathrm{CH}^*(X) = \mathrm{CH}^*(\text{Spec}(\mathbb{C}), h(X))$.

It follows that, for a product of curves $C^n$, we have a decomposition:

\begin{equation}\label{motivedec}
     \mathrm{CH}^*(C^n) \cong \mathrm{CH}^{*-q_1\dots- q_n}(\text{Spec}(\mathbb{C}),\hspace{-20pt}\bigoplus_{q_1,\dots,q_n\in \{0,1,2\}}\bigotimes_{i=1}^n h^{q_i}(C))
\end{equation}

\subsection{Proof of Proposition \ref{chowrel}}
\begin{proof}[Proof of Proposition \ref{chowrel}]
    The relation $p_i^2= 0$ holds by dimension reasons. That $E_{i,j}^2 = (-2g-2)E_{i,j}p_i - 2gp_ip_j$ follows from $$E_{i,j}^2 = \D_{i,j}^2 - 2p_ip_j = -(2g-2)p_i\D_{i,j} - 2p_ip_j = -(2g-2)p_iE_{i,j} - 2gp_ip_j.$$ The relation $p_iE_{i,j} = p_jE_{i,j}$ holds because $p_i\D_{i,j} = \D_{i,j*}(p) = p_j\D_{i,j}$. The relation $$E_{i,j}E_{j,k} = E_{i,j}E_{i,k}+E_{i,k}(p_i+p_j)-(p_i+p_j)E_{j,k}$$ comes from $\D_{i,j}\D_{j,k} = \D_{i,j,k} = \D_{i,j}\D_{i,k}$.

To prove the last relation, assume for simplicity that $n = 2m$, where $m=g+1$. In the decomposition $$h(C\times C) = (h^2(C)\otimes h^0(C)) \oplus (h^1(C)\otimes h^1(C)) \oplus (h^0(C)\otimes h^2(C)),$$ we can use the correspondences determining the projections to $h^2(C)\otimes h^0(C)$ resp. $h^0(C)\otimes h^2(C)$ to show that the divisor $E_{1,2}$ lands in $h^1(C)\otimes h^1(C)$. The class $$R\coloneq \sum_{\{\{i_1,i_2\},\dots,\{i_{2m-1},i_{2m}\}\}\in P_{2m}} E_{i_1,i_2}\cdots E_{i_{2m-1},i_{2m}}$$ is invariant under the permutations of the factors of $C^n$. Combining these two facts, the class $R$ lands in $$(\mathrm{CH}^{*-n}(\text{Spec}(\mathbb{C}), h^{1}(C)^{\otimes n}))^{S_n} = (\mathrm{CH}^{*-n}(\text{Spec}(\mathbb{C}), \text{Sym}^n(h^{1}(C))))$$ in the decomposition (\ref{motivedec}).

By \cite[Proposition 2.6 \& Theorem 2.5]{PTY21}, we have $h^1(C) = h^1(J)$, where $J$ is the Jacobian of $C$, and $\text{Sym}^nh^1(J)=0$ for $n>2g$. It follows that $R=0$.
\end{proof}

\section{A nonvanishing result in codimension $n$}\label{nonvan}

We will now provide cycles $Z_n \in R^n(C^n)$ for $n\geq 2$ which generalize the definitions of the cycles $Z_2 = p_1E_{1,2} = p_1\D_{1,2}-p_1p_2$ and 
\begin{align*}
    Z_3 &= -p_1E_{1,2}E_{1,3} + p_1p_2E_{12}\\
    &=-p_1\D_{\{1,2,3\}} + p_1p_2\D_{2,3}+ p_1p_2\D_{1,3} + p_1p_3\D_{1,2} - 2p_1p_2p_3.
\end{align*}

Let $K_C$ be the canonical divisor on $C$, and $p = K_C/(2g-2)$ where $g(C) = g$. Recall the notation $p_i = \pi_i^*p$ and $E_{i,j}= \D_{i,j}-p_i-p_j$, where $\pi_i \colon C^n \to C$ is the $i^{th}$ projection map and $\D_{i,j}$ is the $(i,j)$-diagonal. Moreover, for $\emptyset \neq I\subset \mathbf{n}$, the class of the $I^{th}$ diagonal as well as the $I^{th}$ diagonal map are both denoted by $\D_I$. Let $p_I \D_I\coloneq{\D_I}_*(p)$. Define $p_{\emptyset}\D_{\emptyset} \coloneq 1$.

We define $$Z_n = \sum_{k=0}^n\sum_{I\subset \mathbf{n},\vert I \vert =k} (-1)^{k}p_I\D_I\prod_{j\notin I}p_j$$
in $R^n(C^n)$. Rewriting this cycle in terms of the divisors $E_{i,j}$ and $p_i$, we obtain $$Z_n = \sum_{k=1}^{n-1}(-1)^{n-k+1}\prod_{i=1}^kp_i\prod_{k\leq j \leq n}E_{k,j} .$$

We have the following vanishing:

\begin{proposition}[=\ref{projvan}]\label{projvan2}
    The cycle $Z_n$ vanishes under the cycle class map and under the projections to any set of $n-1$ factors of $C^n$.
\end{proposition}

We will denote by $\hat{\pi}_i\colon C^n \to C^{n-1}$ the map forgetting the $i^{th}$ factor.

\begin{proof}[Proof of Proposition \ref{projvan2}] Note that we have vanishings $\hat{\pi}_{i*}E_{i,j} = \hat{\pi}_{i*}p_iE_{i,j} = 0$ for $1\leq i \leq n$. The proposition follows from these vanishings together with the description of $Z_n$ in terms of the divisors $E_{i,j}$ and $p_i$, using the relations in Propositions \ref{cohrel} and \ref{chowrel}.
\end{proof}

The aim of this section is to prove the following result:
\begin{theorem}[=\ref{mainthm}]\label{main2}
    For $n\geq 2$, the cycles $Z_n\in R^n(C^n)$ are nonzero for very general curves $C$ of genus $g \geq 2n$.
\end{theorem}

Note that $Z_n$ is symmetric in the indices $1,\dots,n$. This suggests that we can try to obtain $Z_n$ as the pullback from a cycle on the Jacobian $J$ of $C$. Choose a base point $x_0\in C$ and let $\iota \colon C \hookrightarrow J$ denote the inclusion given by $x \mapsto \Ocal_C(x-x_0)$. Let $\phi_n \colon C^n \to J$ denote the map given by the composition of $\iota^n\colon C^n\to J^n$ and the multiplication map $m\colon J^n \to J$.

\begin{proposition}[=\ref{pullback}]\label{wformula}
    We have $Z_n = \phi_n^*W_n$ where $$W_n = \sum_{k=1}^n\frac{(-1)^k}{(g-1)^{n-k+1}}\frac{q_kq_1^{n-k}}{(n-k)!} + \frac{q_1^n}{n!(g-1)^n} \in R^n_{(n)}(J).$$
\end{proposition}

\begin{proof}
By \cite[(1.1)]{P05} and \cite[(2.1)]{P08}, we have $\eta \coloneq \iota^*\theta = \frac{K_C}{2} + x_0 \in CH^1(C)$ and $$l \coloneq (\iota,\phi_n)^*(c_1(\mathcal{P})) = \sum_{i=2}^{n+1}\D_{1,i} -n\pi_1^*x_0 -\sum_{i=2}^{n+1}\pi_i^*x_0 \in CH^1(C\times C^n)$$ where $\mathcal{P}$ denotes the Poincaré line bundle on $J\times J$. 

Consider the diagram
$$\bt C\times C^n \ar[r, "\text{$(\iota,\text{id})$}"]  \ar[d, "\text{$(\text{id},\phi_n)$}"]& J\times C^n \ar[d,  "\text{$(\text{id},\phi_n)$}"]\ar[r,"\text{pr}_2"]& C^n\ar[d, "\phi_n"]\\
C\times J \ar[d, "\text{pr}_1"]\ar[r,"\text{$(\iota,\text{id})$}"] & J \times J \ar[d, "\text{pr}_1"]\ar[r,"\text{pr}_2"]& J\\
C \ar[r, "\iota"] & J& 
\et$$
where $\text{pr}_1$, $\text{pr}_2$ are projection maps to the first and second factors.

We use the base-change formula, the definition of $\mathcal{F}$, the commutativity of the above diagram and the projection formula to find that 

$$\phi_n^*(\mathcal{F}(\theta\cdot [C])) = {\text{pr}_2}_*(\text{pr}_1^*(\eta)\cdot \text{exp}(l))$$
$$= {\text{pr}_2}_*\left(\text{pr}_1^*(K_C/2+x_0)\cdot \text{exp}\left(\sum_{i=2}^{n+1} \D_{1,i}\right)\right)\cdot \text{exp}\left(-\sum_{i=1}^{n}\pi_i^*x_0\right).$$

Taking relevant degrees in the exponential functions, letting $x_0\D_I$ denote the cycle ${\D_I}_*(x_0)$, we find that
\begin{align*}
\phi_n^*q_k = &\sum_{i=1}^{k-1} \sum_{|I| = i}\left((g-1)p_I\D_I + x_0\D_I\right)\left(\sum_{J\subset \mathbf{n}\backslash I, |J| = k-i} x_0\D_J\right)(-1)^{(k-i)}\\
&+ (-1)^k g\left( \sum_{J\subset \mathbf{n}, |J|= k} x_0\D_J\right) + \sum_{I\subset \mathbf{n},|I|=k}\left((g-1)p_I\D_I + x_0\D_I\right)
\end{align*} for $k\geq 1$. In particular, we have $$\phi_n^*q_1 = (g-1)\sum_{1\leq i \leq n}\left(p_i - \pi_i^*x_0\right).$$

We obtain $$\phi_n^*q_1^{n-k} = \sum_{r=0}^{n-k} \sum_{I\subset \mathbf{n}, |I| = r} (-1)^{n-k-r}(n-k)!(g-1)^{n-k} \prod_{i \in I}p_i\prod_{j\in \mathbf{n}\backslash I} \pi_j^*x_0.$$

The part of $\phi_n^*W_n$ not involving $x_0$ is thus equal to $$\sum_{k=1}^n (-1)^k\left(\sum_{I\subset \mathbf{n}, |I|=k} p_I\D_I\right)\left(\prod_{1\leq i \leq n} p_i\right)+\prod_{i \in I}p_i,$$
which equals $Z_n$ by definition. To show that the terms involving $x_0$ cancel each other out, we first look at the coefficient of the terms $$((g-1)p_I\D_I+x_0\D_I)\prod_{J\subset \mathbf{n}\backslash I}p_j\prod_{m\in \mathbf{n}\backslash (I\cup J)}\pi_m^*x_0$$ for $|I|=i>1$ and $n-i> |J| = j \geq 0$. This coefficient equals, considering the terms of $W_n$ involving $q_k$ for $k>i$ and $k=i$ separately, 

\begin{align*}
&\frac{(-1)^k}{g-1}\sum_{k = i+1}^{n-j}\binom{n-j-i}{k-i}(-1)^{k-i}(-1)^{n-k-j} + \frac{1}{g-1}(-1)^i\cdot (-1)^{n-i-j}\\
&= \frac{1}{g-1}\left((-1)^{n-j}\sum_{k'=1}^{n-j-i}\binom{n-j-i}{k'}(-1)^{k'} + (-1)^{n-i-j}\right)= 0
\end{align*} where we substituted $k'=k-i$ and used the identity $$0 = (1 + (-1))^{n-i-j} = \sum_{k'=0}^n\binom{n-i-j}{k'}(-1)^{k'}$$ for $n-i-j>0$.

The remaining terms involving $x_0$ are given by
\begin{align*}
\left(\sum_{k=2}^n\frac{(-1)^k}{g-1}\right.&\left[\left(\sum_{m=1}^{n}((g-1)p_m + \pi_m^*x_m)\left(\sum_{I\subset \mathbf{n}\backslash m, |I| = k-1}x_0\D_I\right)(-1)^{k-1}\right)\right.\\
&\hspace{27pt}\cdot\left( \sum_{r=0}^{n-k} \sum_{J\subset \mathbf{n}\backslash (m\cup I), |J|=r} \prod_{j\in J}p_j\prod_{l \in \mathbf{n}\backslash (m\cup I\cup J)}\pi_l^*x_0 (-1)^{n-k-r}\right)\\
&\hspace{8pt}+ (-1)^{k}g\sum_{I\subset \mathbf{n}, |I|= k} x_0\D_I\left( \sum_{r=0}^{n-k} \sum_{J\subset \mathbf{n}\backslash  I, |J|=r} \prod_{j\in J}p_j\prod_{l \in \mathbf{n}\backslash (I\cup J)}\pi_l^*x_0 (-1)^{n-k-r}\right) \\
&\left.\hspace{8pt}\left.+ \sum_{I\subset \mathbf{n}, |I|=k} x_0\D_I\prod_{j\in \mathbf{n}\backslash I} p_j\right]\right) + \left(\sum_{r=0}^{n}\sum_{J\subset \mathbf{n}, |J|=r} \prod_{j\in J}p_j\prod_{l \in \mathbf{n}\backslash J}\pi_l^*x_0 (-1)^{n-r}\right)(-1)(n-1).
\end{align*}

For $I\subset \mathbf{n}$ with $0< |I| = r\leq n-1$, the term $\prod_{i\in I}p_i\prod_{j\in \mathbf{n}\backslash I} x_0$ thus appears with coefficient 

\begin{align*}
\sum_{k=2}^{n-r}&\left(\frac{(-1)^k}{(g-1)}r\binom{n-r}{k-1}(-1)^{k-1}(-1)^{n-k-(r-1)}(g-1) + (n-r)\binom{n-r-1}{k-1}(-1)^{k-1}(-1)^{n-k-r}\right)\\
&+\frac{(-1)^k}{(g-1)}g\left(\sum_{k=2}^{n-r}\binom{n-r}{k}(-1)^{n-k-r}(-1)^k\right) \underset{k=n-r}{+} \frac{(-1)^{n-r}(-1)^k}{(g-1)}\\
&\hspace{-17.6pt}\underset{\text{from }q_1^n\text{-term}}{+} (-1)(n-1)(-1)^{n-r} \underset{k=n-r+1}{+}(-1)^{n-r+1}r(-1)^{n-r}\\
& = (1+(-1)^{n-r})r + \frac{(-1)^{n-r+1}}{g-1}(n-r) -r + \frac{1}{g-1}\left(g(-(n-r)(-1)^{n-r-1}\right)\\
&\hspace{14pt}-(-1)^{n-r}+(-1)(n-1)(-1)^{n-r} = 0.
\end{align*}

Lastly, the term $\prod_{i=1}^n\pi_ix_0$ appears among the remaining terms with coefficient 
$$\sum_{k=2}^{n}\frac{(-1)^k}{g-1}\left(n\binom{n-1}{k-1}(-1)^{k-1}(-1)^{n-k} + (-1)^kg\binom{n}{k}(-1)^{n-k}\right) + \frac{(-1)^n}{(g-1)} + (-1)^n(-1)(n-1)$$
$$= \frac{1}{g-1}(-1)^{n+1}n +  \frac{g}{g-1}(-1)^{n}(n-1)+\frac{(-1)^n}{(g-1)}+(-1)^{n+1}(n-1) = 0.$$

We conclude that $\phi_n^*W_n = Z_n$ as desired. \end{proof}

Next, we show that the nonvanishings of $Z_n$ and $W_n$ are equivalent.

\begin{proposition}[=\ref{pushf}]\label{pushf2}
    We have $Z_n \neq 0 \iff W_n \neq 0$. Specifically, for the direction $\implies$, we have $\mathcal{F}(\phi_{n*}Z_n)_{(n)} = n!W_n$.
\end{proposition}

\begin{proof}
    The direction $\impliedby$ follows since $Z_n = \phi_n^*W_n$. For the direction $\implies$, we write $$Z_n = \sum_{k=1}^n\frac{(-1)^k}{(g-1)^{n-k+1}}\sum_{I\subset \mathbf{n},\vert I \vert =k} {\D_I}_*(\eta-x_0)\prod_{j\notin I}\pi_j^*(\eta-x_0) + \frac{1}{(g-1)^n}\prod_{i=1}^n\pi_i^*(\eta-x_0).$$ Let $\xi$ denote the class $[C]\cdot \theta$, and let $[k]$ denote multiplication by $k$. Writing $x_0$ for the identity element $\iota_*x_0$ of $J$, we have
    $$\phi_{n*}Z_n = \sum_{k=1}^n\frac{(-1)^k}{(g-1)^{n-k+1}}\binom{n}{k}[k]_*(\xi-x_0)\star (\xi-x_0)^{\star (n-k)} + \frac{1}{(g-1)^n}(\xi-x_0)^{\star n}.$$

    Taking the Fourier transform, noting that $q_0 = g$ \cite[p.2]{P05} and that the Fourier transform replaces the Pontryagin product by the intersection product, we have $\mathcal{F}([k]_*(\xi-x_0)) = (\sum_{i\geq 1}k^iq_i)+(g-1)$ and
    $$\mathcal{F}(\phi_{n*}Z_n) = \sum_{k=0}^n\frac{(-1)^k}{(g-1)^{n-k+1}}\binom{n}{k}\left(\sum_{i\geq 1}k^iq_i + (g-1)\right)\left(\sum_{i\geq 1}q_i + (g-1)\right)^{n-k}.$$

Noting that $$\sum_{k=0}^n\sum_{r=0}^{n-k}\binom{n}{k}\binom{n-k}{r} = \sum_{r=0}^{n}\sum_{k=0}^{n-r}\binom{n}{r}\binom{n-r}{k}$$ and expanding the parentheses in the expression for $\mathcal{F}(\phi_{n*}Z_n)$, we have

    $$\mathcal{F}(\phi_{n*}Z_n)=\sum_{r=0}^n\binom{n}{r}\frac{\left(\sum_{i\geq 1}q_i\right)^r}{(g-1)^{r+1}}\sum_{k=0}^{n-r}(-1)^k\binom{n-r}{k}\left(\sum_{i\geq 1}k^iq_i + (g-1)\right).$$

    For $r< n$, we can simplify $$\sum_{k=0}^{n-r}\binom{n-r}{k}(-1)^kk^i = \left[\left(x\frac{d}{dx}\right)^i\sum_{k=0}^{n-r}\binom{n-r}{k}x^k\right]_{x=-1}$$

    $$ =\left[\left(x\frac{d}{dx}\right)^i(1+x)^{n-r}\right]_{x=-1}$$ which is $0$ unless $i\geq n-r$. When $i = n-r$, this expression equals $(-1)^{n-r}(n-r)!$. Moreover, when $r<n$, we have $$\sum_{k=0}^{n-r}\binom{n-r}{k}(-1)^k = 0.$$

    Substituting into our expression for $\mathcal{F}(\phi_{n*}Z_n)$, we obtain 

$$\mathcal{F}(\phi_{n*}Z_n)=\sum_{r=0}^{n-1}\binom{n}{r}\frac{\left(\sum_{i\geq 1}q_i\right)^r}{(g-1)^{r+1}}\left((-1)^{n-r}(n-r)!q_{n-r}\right)\underset{r=n}{+} \frac{\left(\sum_{i\geq 1}q_i\right)^n}{(g-1)^n}.$$

Taking the $(n)$-part of the Beauville decomposition, we obtain

$$\mathcal{F}(\phi_{n*}Z_n)_{(n)} =\sum_{r=0}^{n-1}\binom{n}{r}\frac{q_1^r}{(g-1)^{r+1}}\left((-1)^{n-r}(n-r)!q_{n-r} \right)+\frac{q_1^n}{(g-1)^n}.$$
Letting $k= n-r$ and noting that $\binom{n}{r}(n-r)! = \frac{n!}{r!}$, we recover $\mathcal{F}(\phi_{n*}Z_n)_{(n)} = n!W_n$.
\end{proof}

We will proceed to show that $W_n$ is nonvanishing in $R^n(J)$ for a very general curve of genus $g\geq 2n$, using a lemma by Fakhruddin \cite[Lemma 4.1]{F96}:

\begin{lemma}\label{fakh} Let $X$, $S$ be smooth connected algebraic varieties and $\pi\colon X \to S$ be a smooth proper morphism. Let $a\in  H^m(X, \mathbb{Q})$. Suppose there exists a subvariety $T$ of $S$ such that for all nonempty open subsets $U$ of $T$, $i^*(a) \neq 0$, where $i\colon \pi^{-1}(U)\hookrightarrow X$
is the inclusion. Then for all nonempty open subsets $V$ of $S$, $j^*(a)\neq 0$, where $j \colon \pi^{-1}(V) \hookrightarrow X$ is the inclusion.
\end{lemma}

We follow the setup and results mentioned in \cite[\S 3]{Y15} in order to use Fakhruddin's lemma to prove the very general nonvanishing of $W_n$. For this, we will view the $q_i$ and $W_n$ as cycles on the self-product of a family of curves of \textit{compact type}, i.e. stable curves with separating nodes. Let $\Mct_{g,1}\subset \ol{\M}_{g,1}$ be the moduli space of $1$-marked compact type curves of genus $g$. Let $\pi \colon \mathcal{C}\to \Mct_{g,1}$ be the universal curve, equipped with the universal section $$x_0\colon \Mct_{g,1} \to \mathcal{C}.$$ Denote by $\mathcal{C}^n$ the $n^{th}$ fiber product of the universal curve over $\M^{ct}_g$. We have a relative Jacobian $\mathcal{J}$ over $\Mct_{g,1}$ and an Abel-Jacobi map
$$\bt[column sep=0.25em, row sep = 3em] \mathcal{C} \ar[rd, "\pi"]\ar[rr, hookrightarrow, "\iota"]& &  \mathcal{J}\ar[ld]\\
&\Mct_{g,1}& \et$$ defined using the section $x_0$. Fiberwise, the Abel-Jacobi map is defined as follows: Let $\cup_i C_i$ be the irreducible components of a $1$-marked curve $(C,x_0)$ of compact type. Suppose that the marked point $x_0$ lies in $C_1$. For every irreducible component $C_i$ of $C$, let $C_1 = C_{i_1},C_{i_2},\dots, C_{i_k}= C_i$ be the shortest sequence of curves connecting $C_1$ to $C_i$. Label the marked points associated to the nodes on $C_{i_1},\dots, C_{i_k}$ connecting these curves by $x_1,\dots, x_{2(k-1)}$ in that order. The Abel-Jacobi map $\iota \colon C \hookrightarrow J = \prod_iJ_i$ is defined by $$z \mapsto (\mathcal{O}_{C_i}(z-x_{2(k-1)}),\dots, \mathcal{O}_{C_{i_2}}(x_3-x_2), \mathcal{O}_{C_{i_1}}(x_1-x_0)) \in \prod_{j=1}^kJ_{i_k}$$ and $z\mapsto \mathcal{O}_{C_l}$ in $J_l$ for $l\neq i_1,\dots, i_k$. Note that, if $C_{i_j}$ has genus $0$ for some $1\leq j \leq k$, then $J_{i_j}$ is trivial.

We have a Poincaré line bundle $\mathcal{P}$ on $\mathcal{J}\times \mathcal{J}$, and can thus define a Fourier transform $\mathcal{F}\colon \mathrm{CH}(\mathcal{J}) \to  \mathrm{CH}(\mathcal{J})$. We have a Beauville decomposition $$\mathrm{CH}^*(\mathcal{J}) = \bigoplus_{k\geq 0,i\in \mathbb{Z}} \mathrm{CH}^k_{(i)}(\mathcal{J})$$ as before. Let $\theta$ be the class of the universal theta divisor on $\mathcal{J}$. The restriction of $\theta$ to the Jacobian $J = \prod_i J_i$ of a curve $C= \cup C_i$ is given by $\sum_i \text{pr}_i^* \theta_i$, where $\theta_i$ is the theta divisor on $J_i$ and $\text{pr}_i$ the projection to the factor $J_i$. Let $[\mathcal{C}]$ denote the image $[\iota(\mathcal{C})]$. Define cycles $q_i = \mathcal{F}(\theta \cdot [\mathcal{C}]_{(i)})\in \mathrm{CH}^i_{(i)}(\mathcal{J})$ and $W_n\in \mathrm{CH}^n_{(n)}(\mathcal{J})$ by the formula in Proposition \ref{wformula}. Restricting to a smooth fiber $C$ of $\pi$, we recover the previously defined cycles $q_i,W_n \in R^*(J)$.

Suppose that $W_n = 0$ over a very general point of $\Mct_{g,1}$. In this case, we can find a nonempty open set $U\subset \Mct_{g,1}$ such that $W_n\vert_U\coloneq W_n|_{\mathcal{J}_U} = 0$ by Theorem \ref{spreadingout} below (\cite[Theorem 1.2]{V14}). The process of extending a cycle vanishing over a very general point to a cycle vanishing over a nonempty open set is referred to as ``spreading out".

\begin{theorem}\label{spreadingout}
    Let $\pi: \mathcal{X} \to B$ be a smooth projective morphism of varieties over $\mathbb{C}$, where $B$ is smooth irreducible
and quasi-projective, and let $\mathcal{Z} \subset \mathcal{X}$ be a codimension $k$ cycle. Assume that the restriction $Z_t \subset X_t$ of $\mathcal{Z}$ to any fiber $X_t$ has codimension $k$. If for a very general $t \in B$ the cycle $Z_t=0$ in $\mathrm{CH}^k(X_t)$, there exist a Zariski open set $U\subset B$ such that $Z|_{\mathcal{X}_U}=0$, where $\mathcal{X}_U \coloneq \pi^{-1}(U)$.
\end{theorem}

If $W_n\vert_U=0$, the cycle $W_n\vert_U$ also vanishes under the cycle class map $cl \colon \mathrm{CH}(\mathcal{J}|_U) \to H^*(\mathcal{J}|_U)$. Decomposing the cohomology $$H^m(\mathcal{J},\mathbb{Q}) = \bigoplus_{i+j = m} H^j(\Mct_{g,1}, R^i\pi_*\mathbb{Q})$$ using the Leray spectral sequence, the image of $\mathrm{CH}^i_{(j)}(\mathcal{J})$ under the cycle class map lands in $H^j(\Mct_{g,1}, R^{2i-j}\pi_*\mathbb{Q})$, see \cite[(2.11)]{Y14}. In particular, if $W_n|_U=0$, we must have $cl(W_n|_U)=0\in H^n(U, R^n\pi_*\mathbb{Q})$. To prove that this cannot be the case for $g\geq 2n$, it is by Lemma \ref{fakh} enough to find a closed subvariety $T\subset \Mct_{g,1}$ such that, for any nonempty open set $U\subset T$, the restriction $W_n|_{\pi^{-1}(U)} \neq 0$.

\begin{proposition}\label{jacnonvan}
    The cycle $W_n$ is nonvanishing in $R^n(J)$ for a very general curve $C$ of genus $g\geq 2n$. Precisely, for any linear combination $\alpha = \sum_{k=1}^nA_kq_kq_1^{n-k}$ with not all $A_k=0$, we can find a family of $1$-pointed curves $\mathcal{C}_T\to T$ of compact type such that, for any nonempty open set $V\subset T$, we have $\alpha\neq0$ in the Chow ring $\mathrm{CH}(\mathcal{J}_T|_V)$ of the corresponding relative Jacobian $\mathcal{J}_T\to T$ restricted to $V\subset T$.
\end{proposition}

\begin{proof} We begin with the case $g = 2n$. Construct $2^{n-1}$ families of $1$-pointed curves $\mathcal{C}_{T_I}\to T_I$, indexed by subsets $I\subset \mathbf{n}$ such that $n\notin I$, as follows: Take a chain $C_1\dots,C_n$ of smooth curves of genus $2$. For $1\leq i \leq n-1$, mark $C_i$ with points $c_i,x_i$, and $C_n$ with a point $x_n$. For a given $I$, glue the curves together as follows: $C_i$ is glued to $C_{i+1}$ at either $c_i\sim c_{i+1}$, $x_i\sim x_{i+1}$, $c_i\sim x_{i+1}$ or $x_i\sim c_{i+1}$ depending on the situations $i,i+1\in I$, $i,i+1 \notin I$, $i\in I$ but $i+1\notin I$ or $i\notin I$ but $i+1\in I$ respectively. Consider the family of such curves obtained by fixing the points $c_i$ and letting the $x_i$ vary. Let $\mathcal{C}_{T_I}$ be the closure in $\mathcal{C}$ of this family, and $T_I\subset \Mct_{g,1}$ the closure of the base. We have a canonical isomorphism $T_I \cong C_1\times\cdots\times C_n$ via $[(C,x)]\in T_I \mapsto (x_1,\dots,x_n)\in \prod_{i=1}^nC_i$. 

Consider a subset $I\subset \mathbf{n}$ with $n\notin I$. Let $J_i$ be the Jacobian of $C_i$ for $1\leq i \leq n$, and $\mathcal{J}_{T_I}$ be the relative Jacobian over $T_I$. Embed the curve $\mathcal{C}_{T_I}\hookrightarrow \mathcal{J}_{T_I}$ using the Abel-Jacobi map for compact type curves, with respect to the base point on $C_1$ which is the marked point on $C = \bigcup_{i=1}^nC_i$. Precisely, the relative Abel-Jacobi map $\psi$ is defined, assuming that $C_i$ is glued to $C_{i+1}$ in points $s_i,t_{i+1}$ for $1\leq i\leq n-1$ and $t_1$ is the marked point on $C_1$, by mapping a point $z\in C_i$ for $1\leq i \leq n$ to the point $$((\Ocal_{C_{j}}(s_{j}-t_{j}))_{1\leq j\leq i-1},\Ocal_{C_i}(z-t_i),(\mathcal{O}_{C_{j'}})_{i+1\leq j' \leq n })\in \prod_{j=1}^{i-1}J_{j} \times J_i\times \prod_{j'=i+1}^nJ_{j'}.$$
The corresponding map on $C_i \to \prod_{i=1}^nJ_i$ for $1\leq i \leq n$ is denoted $\psi_i$.

We have an isomorphism $\mathcal{J}_{T_I}\cong J\times T_I$, where $J = \prod_{i=1}^n J_i$, and thus a Künneth decomposition in cohomology. For $\pi_{I} \colon \mathcal{J}_{T_I} \to T_I$, consider the cycle class map $$cl\colon CH^i_{(j)}(\mathcal{J}_{T_I})\to H^{j}(T,R^{2i-j}{\pi_{{T_I}*}}\mathbb{Q}) = \bigoplus_{\substack{\sum_{k=1}^{n}a_k = 2i-j\\ \sum_{k=1}^{n}b_k = j}}\bigotimes_{k=1}^{n}H^{a_k}(J_k)\otimes H^{b_k}(C_k).$$ For $\alpha \in H^{j}(\mathcal{J}_{T_I})$, denote by $\alpha^{[(a_k)_{1\leq k \leq n},(b_k)_{1\leq k \leq n}]}$ the component of $\alpha$ corresponding to the degrees $((a_k)_{1\leq k \leq n},(b_k)_{1\leq k \leq n})$ in the Künneth decomposition. For simplicity, we write $$\alpha^{[\ul{1}]}\coloneq \alpha^{[(1)_{1\leq k \leq n},(1)_{1\leq k \leq n}]}.$$

\begin{lemma}\label{pickcurves}
    We can pick $C_1,\dots,C_n$ such that for $\alpha \in H^{2n}(\mathcal{J})$, if $\alpha^{[\ul{1}]} \neq 0$ on $T_I$, then $\alpha^{[\ul{1}]}\neq 0$ on any nonempty open subset $V\subset T_I$.
\end{lemma}

\begin{proof}
    It is enough to choose the curves such that if $\alpha^{[\ul{1}]}\neq 0$ on $T_I$, then this class is not supported on a divisor of $T_I$. In other words, it would be sufficient to pick the curves $C_1,\dots, C_n$ such that there is no nonzero divisor class in $H^1(C_i)\otimes H^1(C_j)$ for $1\leq i \neq j \leq n$. By \cite[Theorem 11.1]{BL}, it is enough to find curves such that $\text{Hom}(J_i,J_j)= 0$ for $i\neq j$. If $J_i,J_j$ are simple, a nonzero element of $\text{Hom}(J_i,J_j)= 0$ must be an isogeny. Indeed, we can find infinitely many pairwise non-isogenous simple abelian varieties of dimension $2$, since the number of abelian varieties isogenous to a given abelian variety is countable.
\end{proof}

From now on, we assume that $C_1,\dots, C_n$ are such that the property in Lemma \ref{pickcurves} is satisfied. For $I\subset \mathbf{n}$ with $n\notin I$, let $I'\subset \mathbf{n}$ denote the subset defined by $1\in I \iff 1\notin I'$, $i\in I \iff i \in I'$ for $2\leq i \leq n-1$ and $n \notin I'$. Let $I''\subset \mathbf{n-1}$ denote the set $I\backslash (1\cap I) = I'\backslash (1\cap I')$ with elements shifted by $-1$. Let $q_{I,k}$ denote the class $q_k$ on $\mathcal{J}_{T_I}$ defined using the embedding $\iota_I\colon \mathcal{C}_{T_I}\hookrightarrow \mathcal{J}_{T_I}$.

Let $P_n$ denote the following property: For each linear combination $\sum_{1\leq k \leq n} A_kq_kq_1^{n-k}$ with not all $A_k = 0$, there is a subset $I\subset \mathbf{n}$ with $n\notin I$ such that the part $(\sum_{1\leq k \leq n} A_kq_kq_1^{n-k})^{[\ul{1}]}$ is nonvanishing over any nonempty open subset $V$ of $T_I$.

The base case $P_2$ was proven to be true by Yin \cite{Y15}. Let $n = n_0\geq 3$ and suppose that $P_{n_0-1}$ is true. We will prove that $P_n$ holds for $n = n_0$. Consider a linear combination $\alpha = \sum_{k=1}^n A_k q_{k}q_1^{n-k}$ with not all $A_k = 0$. Let $\alpha_{I}$ denote the restriction $\sum_{k=1}^n A_kq_{I,k}q_{I,1}^{n-k}$ of $\alpha$ to $\mathcal{J}_{T_I}$. Similarly, $\alpha_{I'}$ is the class $\sum_{k=1}^n A_kq_{I',k}q_{I',1}^{n-k}$ on $\mathcal{J}_{T_{I'}}$. 

We will investigate what happens when we replace $I$ by $I'$ and the corresponding Abel-Jacobi maps $\psi_i$ by $\psi'_i$. Decomposing the class $[\text{Im}(\psi_i)] = a_i + b_i$, where $a_i$ contains a nonzero element of $H^3(J_1)\otimes H^1(C_1)$ in its decomposition and $b_i$ does not, the images $[\text{Im}(\psi'_i)]$ satisfy $[\text{Im}(\psi'_i)] = -a_i + b_i$ for $2\leq i \leq n$. Moreover, we have $[\text{Im}(\psi'_1)] = -a_1 + b_1 + h'_1$ for some $$h_1' \in H^1(J_1)\otimes H^1(C_1)\otimes\bigotimes_{2\leq i \leq n} (H^4(J_i)\otimes H^0(C_1)).$$
By \cite[Proof of Proposition 3.4]{Y15}, we find that $h'_1\neq 0$.

The classes $q_{I,k}$ for $1\leq k \leq n$ are recovered by taking the $(k)$-part of the image $[\mathcal{C}_{T_I}] = \sum_{i=1}^n [\text{Im}(\psi_i)]$, intersecting it by $\theta = \sum_{i=1}^n\text{pr}^*_i\theta_i$ where $\text{pr}_i$ denotes the projection of $J\times T_I$ to $J_i$, and applying the Fourier transform. Denoting $\mathcal{\F}(cl(\theta)\cap h'_1)$ by $h_1$, letting $q_{I,k}= r_{I,k} + s_{I,k}$ where $r_{I,k}$ contains a nonzero class in $H^1(J_1)\otimes H^1(C_1)$ in its decomposition and $s_{I,k}$ does not for $1\leq k \leq n$, we deduce that $q_{I',1} = -r_{I,1} + s_{I,1} + h_{I,1}$ where $h_{I,1}\neq 0$. For $2\leq k \leq n$, we obtain $q_{I',k} = -r_{I,k} + s_{I,k}$. Note that, when calculating $(\alpha_I+\alpha_{I'})^{[\ul{1}]}$, we can assume that $r_{I,k}^2 = r_{I,k}\cdot h_{I,1} = h_{I,1}^2 = 0$, since these classes are supported in codimension $2$ for some curve $C_i$. 

Writing $q_k = q_{I,k}$, $s_k = s_{I,k}$, $r_k=r_{I,k}$ and $h_1 = h_{I,1}$ for simplicity, we have 
\begin{align*}
(\alpha_I + \alpha_{I'})^{[\ul{1}]} =&\left[\sum_{k=2}^{n-1}A_k(r_k+s_k)((n-k)r_1s_1^{n-k-1}+s_1^{n-k})\right.\\
&+\sum_{k=2}^{n-1}A_k(-r_k+s_k)(s_1^{n-k} + (n-k)(h_1-r_1)s_1^{n-k-1})\\
&\Biggl.+A_1((r_1 + s_1)^n+s_1^n +n(-r_1+h_1)s_1^{n-1}\Biggr]^{[\ul{1}]}\\
= &\left[\left(\sum_{k=2}^{n-1}A_k (2s_ks_1^{n-k}+(n-k)h_1s_ks_1^{n-k-1})\right)+A_1(2s_1^n +nh_1s_1^{n-1})\right]^{[\ul{1}]}.
\end{align*}

We also have $(s_ks_1^{n-k})^{[\ul{1}]} = 0$, since this class must be supported in codimension $2$ on some $C_i$ by the pigeonhole principle.

Thus, we can further simplify $$(\alpha_I + \alpha_{I'})^{[\ul{1}]}= \left[h_1\left(\left(\sum_{k=2}^{n-1}A_k (n-k)s_ks_1^{n-k-1}\right)+A_1ns_1^{n-1}\right)\right]^{[\ul{1}]}.$$ 

Since $h_1$ lies in $H^1(J_1)\otimes H^1(C_1) \otimes \bigotimes_{i=2}^n (H^0(J_i)\otimes H^0(C_i))$, the class $(h_1s_ks_1^{n-k-1})^{[\ul{1}]}$ for $1\leq k \leq n-1$ will be equal to $h_1\otimes (q_{I'',k}q_{I'',1}^{(n-1-k)})^{[\ul{1}]}$, where $$(q_{I'',k}q_{I'',1}^{n-1-k})^{[\ul{1}]}\in \bigotimes_{i=2}^{n}H^{1}(J_i)\otimes H^{1}(C_i) \subset \mathrm{H}(\mathcal{J}_{T_{I''}}).$$ Since $h_1\neq 0$, if not all $A_k$ vanish for $1\leq k \leq n-1$, there is a set $I''$ such that $(\alpha_I + \alpha_{I'})^{[\ul{1}]}$ does not vanish on $T_I$ by our induction assumption. If instead $A_k = 0$ for $1\leq k \leq n-1$, we have $\alpha_I^{[\ul{1}]} = A_nq_n^{[\ul{1}]} = A_nr_n^{[\ul{1}]}$ is nonzero over $T_I$. Indeed, on $T_I$, the class $q_n^{[\ul{1}]} = \mathcal{F}(\theta \cdot [\text{Im}(\psi_n)]_{(n)})^{[\ul{1}]}$ is a product of nonzero classes in $H^1(J_i)\otimes H^1(C_i)$, see \cite[Proof of Proposition 3.14]{Y15}. In both cases, we have proven that $\alpha_I^{[\ul{1}]}$, and hence $\alpha_I$, must be nonzero on $T_I$ for some choice of $I$.

To finish the case $n=2g$, we need to show that $\alpha_I$ does not vanish when restricting to an open set of the base $T_I$. This follows from our choice of curves and Lemma \ref{pickcurves}.

Finally, we note that the case $g>2n$ can be proven using the same method, using a sequence $C_1,\dots,C_{n}$ of curves of genus $2$, another fixed marked point $c_{n}$ on $C_{n}$ and a fixed curve $C_{n+1}$ of genus $g-2n$ attached to $c_n\in C_{2n}$ at a fixed point $c_{2n+1}\in C_{2n+1}$.\end{proof}

We conclude with the proof of Theorem \ref{main2}.
\begin{proof}[Proof of Theorem \ref{main2}]
    Combine the Propositions \ref{wformula}, \ref{pushf2} and \ref{jacnonvan}.
\end{proof}

\begin{remark}
    It would be desirable to know whether the bound $g\geq 2n$ is sharp for the nonvanishing of $Z_n$ for a very general curve of genus $g$.
\end{remark}

\section{Relations in $R^2(C^n)$ and $R^3(C^3)$}\label{co23}

We first obtain the relations in $R^2(C^n)$ for a very general curve of genus $g\geq 6$. In the special case of $n=2$, we only require $g\geq 4$ by \cite{Y15}.

\begin{proposition}[$\subset$ \ref{23rel}]\label{n2}
    Let $C$ be a very general curve of genus $g\geq 6$. For $n\geq 2$, we have the following generating relations for $R^2(C^n)$: $p_i^2 = 0$ for $1\leq i \leq n$, $$E_{i,j}^2 = (-2g-2)E_{i,j}p_i - 2gp_ip_j, E_{i,j}p_i = E_{i,j}p_j$$ for $1\leq i<j\leq n$, and $$E_{i,j}E_{j,k} = E_{i,j}E_{i,k}+E_{i,k}(p_i+p_j)-(p_i+p_j)E_{j,k}$$ for $1\leq i,j,k\leq n$ distinct with $i<j,k$.
\end{proposition}

\begin{proof}
Let $I\subset R_n \coloneq \C[\{{p_i}\}_{1\leq i \leq n},\{{E_{i,j}}\}_{1\leq i<j \leq n}\}]$ be the homogeneous ideal generated by the relations in Proposition \ref{chowrel}, where the $p_i$, $E_{i,j}$ are viewed as formal variables in $R_n$. Let $\alpha \in R_n/I$ be an element of degree $2$ that vanishes under the map $R_n/I \to R^*(C^n)$. The class $\alpha$ vanishes under the map to $RH^*(C^n)$, and must therefore be a linear combination of relations from Proposition \ref{cohrel}. The relation $E_{i,j}^2-2gp_ip_j$ holds in Chow modulo the relation $p_iE_{i,j}$. Thus, we can write $\alpha$ as a linear combination of cycles $p_iE_{i,j}$ for $i<j$ and $E_{i,j}E_{j,k}-p_jE_{i,k}$ for $1\leq  i,j,k \leq n$ distinct. 

For fixed $i,j$, multiplying $\alpha$ by $\prod_{1\leq k \leq n, k\neq i,j}p_k$ and pushing down to $C^2$ via the projection map $\pi_{i,j}$ gives the multiple of $p_iE_{i,j}$ that appears in $\alpha$. By the nonvanishing of $p_iE_{i,j}$ on a very general curve of genus $g\geq 4$, this shows that the term $p_iE_{i,j}$ has coefficient $0$ in $\alpha$. The class $\alpha$ can thus be written as a linear combination of cycles $E_{i,j}E_{j,k}-p_jE_{i,k}$. Moreover, since $$(E_{i,j}E_{j,k}-p_jE_{i,k})-(E_{i,j}E_{i,k}-p_iE_{j,k}) = p_iE_{i,k} - p_jE_{j,k},$$ we can assume that at most one term of $\alpha$ contains precisely the indices $i,j,k$. Thus, for fixed $i,j,k$, multiplying by $\prod_{1\leq k \leq n, l\neq i,j,k}p_l$ and pushing down to $C^3$ via $\pi_{i,j,k}$, we obtain a term which is the multiple of $E_{i,j}E_{j,k}-p_jE_{i,k}$ that appears in $\alpha$. To prove that $\alpha = 0$, it remains to show that the class $E_{i,j}E_{j,k}-p_jE_{i,k}$ is nonvanishing for a very general curve of genus $g\geq 6$. Indeed, multiplying $E_{i,j}E_{j,k}-p_jE_{i,k}$ by the class $p_i$ gives $$p_iE_{i,j}E_{j,k}-p_ip_jE_{i,k} = p_j(E_{i,j}E_{j,k}-p_iE_{i,k}),$$ which is equal to the class $Z_3$ of Theorem \ref{mainthm}. Since $Z_3\neq 0$ for a very general curve of genus $g\geq 6$, we deduce that $\alpha = 0$ and hence that the relations in $R^2(C^n)$ are precisely the ones containing at most two indices in Proposition \ref{chowrel}.
\end{proof}

\begin{remark}
    It is possible that the requirement $g\geq 6$ for $R^2(C^n)$ can be replaced e.g. by $g\geq 4$. This would be the case if the class $E_{1,2}E_{1,3}-p_1E_{2,3}$ were nonvanishing for a very general curve of genus $4$.
\end{remark}

We proceed with $R^*(C^3)$ for a very general curve $C$ of genus $g\geq 6$.

\begin{proposition}[$\subset$ \ref{23rel}]
    Let $C$ be a very general curve of genus $g\geq 6$. The relations in $R^*(C^3)$ are generated by the first four types of relations in Proposition \ref{chowrel} for $1\leq i,j,k\leq 3$.
\end{proposition}

\begin{proof}
    The relations in $R^2(C^3)$ are known from Proposition \ref{n2}. We will find the relations of $R^3(C^3)$. In $RH^3(C^3)$ for $g\geq 6$, the relations are given by those in Proposition \ref{cohrel} for $1\leq i,j,k \leq 3$. As in the proof of Proposition \ref{n2}, let $I\subset R_3$ be the ideal generated by the relations in Proposition \ref{chowrel}, and $J\subset R_3$ the ideal generated by the relations in cohomology (Proposition \ref{cohrel}). Letting $\alpha \in J/I$ be a degree $3$ element which vanishes under the map to $R^3(C^3)$, we note that many degree $3$ terms in $J$ are linearly dependent in $J/I$. A basis for $J/I$ is given by the cycles $$p_1p_3E_{1,2},\hspace{5pt}p_1p_2E_{1,3},\hspace{5pt} p_1p_2E_{2,3},\hspace{5pt}p_1p_2E_{1,3},\hspace{5pt} p_1p_2E_{2,3},\hspace{5pt} p_1E_{1,3}E_{1,2}.$$

    Let $$\alpha = C_0p_1p_3E_{1,2}+C_1p_1p_2E_{1,3}+C_2p_1p_2E_{2,3}+C_3p_1p_2E_{1,3}+C_4 p_1p_2E_{2,3}+C_5p_1E_{1,3}E_{1,2}$$ be a linear combination of these cycles for constants $C_i$, $0\leq i \leq C_5$.

    For $i=1,2,3$, denote by $\hat{\pi}_i\colon C^3 \to C^{2}$ the map forgetting the $i^{th}$ factor. Projecting under $\hat{\pi}_1$, using that $$\hat{\pi}_{1*}p_1E_{1,2}E_{1,3} = \hat{\pi}_{1*}p_2(E_{1,2}E_{2,3}-p_1E_{1,3} + p_1E_{2,3}) = p_2E_{2,3},$$ we obtain
$$\hat{\pi}_{1*}\alpha= (C_2 + C_5)p_2E_{2,3} = 0,$$
giving $C_2 + C_5 = 0$ from the nonvanishing of the FP-cycle for a very general curve of $g\geq 4$. Here, we used the fact that $\hat{\pi}_{i*}E_{i,j} = \hat{\pi}_{i*}p_iE_{i,j} = 0$. Similarly, we have $\hat{\pi}_{2*}\alpha = C_1p_1E_{1,3}$ and $\hat{\pi}_{3*}\alpha = C_0p_1E_{1,2},$ giving us $C_1 = C_0 = 0$.

Thus, we can write $\alpha$ as a multiple of the class $$Z_3 \coloneq p_1p_2E_{2,3}- p_1E_{1,2}E_{1,3},$$ which was proven to be nonzero for a very general curve of genus $g\geq 6$ in Section \ref{nonvan}. It follows that $\alpha = 0$ in $J/I$, and hence that the only relations in $R^3(C^3)$ are those coming from degree $3$ elements of $I$.
\end{proof}

\section{Tautological zero-cycles on $C^4$}\label{n4}

We begin with an introduction to infinitesimal invariants, since they will be used to show the nonvanishings of certain cycles in $R^4(C^4)$ for a very general curve of genus $g\geq 8$. For more background, we refer to Green-Griffiths \cite{GG03}, Verni \cite{Ve26} and Voisin \cite{V26}.

\subsection{Infinitesimal invariants}

Let $\pi \colon \mathcal{X}\to B$ be a family of smooth projective complex varieties. Let $\mathcal{Z}\subset \mathcal{X}$ be a codimension $k$ cycle such that the restriction $Z_b$ of $\mathcal{Z}$ to $X_b = \pi^{-1}(b)$ for every $b\in B$ is a codimension $k$ cycle cohomologous to zero.

\begin{definition}
    The \textit{infinitesimal invariant} $\delta \mathcal{Z}$ is defined to be the image of the Dolbeault cohomology class $[\mathcal{Z}]\in H^k(\mathcal{X},\Omega_{\mathcal{X}}^k)$ of $\mathcal{Z}$ under the map $$H^k(\mathcal{X},\Omega_{\mathcal{X}}^k)\to H^0(B,R^k\pi_*\Omega_X^k).$$ Restricting $\delta\mathcal{Z}$ to a fiber $X_b$, we obtain the invariant $$\delta\mathcal{Z}(b) \coloneq [\mathcal{Z}]|_{X_b}\in H^k(X_b,\Omega_{\mathcal{X}}^k|_{X_b}).$$
\end{definition}

To be able to study these invariants, we can define invariants $\delta_i\mathcal{Z}\in H^0(B,\text{Gr}_L^i(R^{k}\pi_*\Omega_{\X}^k))$ for $i\geq 1$ for the graded parts $\text{Gr}_L^i(R^{k}\pi_*\Omega_{\X}^k)$ with respect to the filtration 
$$L^i\Omega_{\mathcal{X}}^k \coloneq \pi^*\Omega_B^i\wedge \Omega_{\mathcal{X}}^{k-i}$$ of $\Omega_{\X}$. Similarly, we can restrict these invariants to any fiber $X_b$ via $$\delta_i\mathcal{Z}(b)\coloneq \delta_i\mathcal{Z}|_{X_b} \in\text{Gr}_L^i(H^k(X_b,\Omega_{\X}^k|_{X_b})).$$

These graded parts can be computed via spectral sequences, see \cite[(14)]{V26}. In particular, if $\mathcal{X}$ has dimension $n$, the deepest parts $\text{Gr}_L^n(R^{n}\pi_*\Omega_{\X}^n)$ resp. $\text{Gr}_L^n(H^n(X_b,\Omega_{\X}^n|_{X_b}))$ can be calculated explicitly. Precisely, letting $\mathcal{H}^{p,q}\coloneq R^q\pi_*\Omega^p_{\X/B}$, $H^{p,q}(X_b) \coloneq H^q(X_b,\Omega_{X_b}^p)$ and $\ol{\nabla}_p(\alpha \otimes w) = \ol{\nabla}(\alpha)\wedge w$ for $\alpha \in H^{p,q}(X_b)$, $w\in \Omega_{B,b}$ be the map induced by the Gauss-Manin connection, we have
$$ \text{Gr}_L^n(R^{n}\pi_*\Omega_{\X}^n) = \frac{\mathcal{H}^{0,n}\otimes \Omega_B^n}{\ol{\nabla}_{n-1}(\mathcal{H}^{1,n-1}\otimes \Omega_B^{n-1})}$$ 
resp.
$$ \text{Gr}_L^n(H^n(X_b,\Omega_{\X}^n|_{X_b})) = \frac{H^{0,n}(X_b)\otimes \Omega_{B,b}^n}{\ol{\nabla}_{n-1}(H^{1,n-1}(X_b)\otimes \Omega_{B,b}^{n-1})}.$$ 

Moreover, the cup product induces maps 
\begin{align*}
H^0(B,\text{Gr}_L^i(R^{k}\pi_*\Omega_{\X}^k))\otimes H^0(B,\text{Gr}_L^{j}(R^{k}\pi_*\Omega_{\X}^k)) &\to H^0(B,\text{Gr}_L^{i+j}(R^{2k}\pi_*\Omega_{\X}^{2k}))\\
\hspace{-29pt}\delta_i\alpha\otimes \delta_j\beta &\mapsto \delta_{i+j}(\alpha\beta)\\
\text{Gr}_L^i(H^k(X_b,\Omega_{\X}^k|_{X_b}))\otimes \text{Gr}_L^{j}(H^k(X_b,\Omega_{\X}^k|_{X_b})) &\to \text{Gr}_L^{i+j}(H^{2k}(X_b,\Omega_{\X}^{2k}|_{X_b}))\\
\hspace{-29pt}\delta_i\alpha(b)\otimes \delta_j\beta(b) &\mapsto \delta_{i+j}(\alpha\beta)(b).
\end{align*}

In our scenario, we will be interested in the two isomorphic families $\mathcal{X}_{12}= \mathcal{C}^2\to \M_g$, $\mathcal{X}_{34}= \mathcal{C}^2\to \M_g$ and their product $\mathcal{X} = \mathcal{X}_{12}\times_{\M_g}\mathcal{X}_{34} = \mathcal{C}^4\to \M_g$ of
$n$-fold powers $$\mathcal{C}^n \coloneq \underbrace{\mathcal{C}\times_{\M_g} \dots \times_{\M_g} \mathcal{C}}_\text{$n$ times}$$ of smooth curves of genus $g\geq 8$.

The infinitesimal invariant of the relative cycle $\alpha_{12} \coloneq p_1E_{1,2}$ in $\pi \colon \mathcal{X}_{12}\to {\M_g}$ for $g\geq 4$ was shown to be nonzero in Green-Griffiths \cite{GG03}. The first invariant $\delta_1\alpha_{12}$ will vanish, since $\alpha_{12}$ vanishes under the Albanese map, see \cite[pp.22,48]{GG03}. More importantly, Green and Griffiths described a feature of the second infinitesimal invariant $\delta_2\alpha_{12}(b)\in \text{Gr}_L^2(H^2(X_b,\Omega_{\X}^2|_{X_b}))$ in \cite[(4.4)]{GG03} that allowed them to deduce the nonvanishing, see Theorem \ref{gg}.

Let $T = T_b\M_g$, $V = H^0(\Omega_{C})$ and $U = (V\otimes V^*)\oplus (V^*\otimes V)\subset H^1(\Omega_{C\times C})$. Note that $\delta_2\alpha_{12}(b)\in \text{Gr}_L^2(H^2(X_b,\Omega_{\X}^2|_{X_b}))$ lies in the space $$\frac{\wedge^2V^*\otimes \wedge^2T^*}{\ol{\nabla}_{1}(U\otimes T^*)}\subset \frac{H^2(\Ocal_{C\times C})\otimes \Omega_{{\M_g},b}^2}{\ol{\nabla}_{1}(H^1(\Omega_{C\times C})\otimes \Omega_{{\M_g},b}^{1})}$$ by the symmetry of $\alpha_{12}$ upon interchanging the two factors of $\mathcal{C}\times_{\M_g} \mathcal{C}$.

By duality, we can instead view $\delta_2\alpha_{12}(b)$ as an element of $$(\text{ker}(\wedge^2 V \otimes \wedge^2T \to U\otimes T))^*.$$

\begin{theorem}[Green-Griffiths]\label{gg} For $b\in B$, let $C\coloneq \mathcal{C}|_{\pi^{-1}(b)}$. Let $\theta_p$, $\theta_q$ be Schiffer variations around points $p,q$ in $C$, as defined in \cite[p.12]{GG03}. Let $\omega,\varphi\in H^0(\Omega_C(-p-q))$. The second infinitesimal invariant $\delta_2\alpha_{12}$ satisfies 
   $$\delta_2\alpha_{12}(b)(\omega \wedge \varphi\otimes \theta_p\wedge \theta_q) = A(\omega'(p)\varphi'(q)-\omega'(q)\varphi'(p))$$ as an element of $(\text{ker}(\wedge^2 V \otimes \wedge^2T \to U\otimes T))^*$, for a scalar multiple\footnote{With the convention $K_C\times K_C - (2g-2)K_{\D_{1,2}}$ for the FP-cycle, we have $A=1$.} $A\neq 0$. Choosing $p,q,\omega,\varphi$ such that this expression is nonzero, it follows that $\delta_2\alpha_{12}(b)\neq 0$.
\end{theorem}

\subsection{Nonvanishing results in $R^4(C^4)$}

Let $C$ be a very general curve of genus $g\geq 8$. Let $I\subset \C[\{{p_i}\}_{1\leq i \leq 4},\{{E_{i,j}}\}_{1\leq i<j \leq 4}\}]$ correspond to the ideal generated by the known relations in $R^4(C^4)$. Assume that $\alpha$ is a nonzero degree $4$ term in $\C[\{{p_i}\}_{1\leq i \leq 4},\{{E_{i,j}}\}_{1\leq i<j \leq 4}\}]/I$ which vanishes when viewed as a class in $R^4(C^4)$. By comparing the known relations in $R^4(C^4)$ with those in cohomology, the element $\alpha$ lies the ideal generated by cycles of the form $p_iE_{i,j}$ for $i\neq j$ and $E_{i,j}E_{j,k} - p_jE_{i,k}$ for $i,j,k$ distinct. Note that $(E_{i,j}E_{j,k} - p_jE_{i,k})D_1D_2$ for any $D_1,D_2 \in R^1(C^4)$ lands in the ideal generated by the relations $p_lE_{l,m}$ for various $l,m$. Thus, we can make the following assumptions:

\begin{itemize}
    \item The class $\alpha$ consists entirely of terms divisible by $p_iE_{i,j}$ for various $i,j$
    \item If $p_iE_{i,j}$ appears among the terms in $\alpha$, then $i<j$
    \item No term contains $p_ip_jE_{i,j}$ or a square $E_{i,j}^2$ or $p_i^2$
\end{itemize}

Next, using the known relations in $R^*(C^4)$, we can assume:
\begin{itemize}
    \item If $E_{i,j}E_{i,k}$ appears in a term of $\alpha$, then $i<j,k$
\end{itemize}
Indeed, if a term contains $E_{i,j}E_{i,k}$ with $j<i$, we can substitute $$E_{i,j}E_{j,k} = E_{i,j}E_{i,k}+E_{i,k}(p_i+p_j)-(p_i+p_j)E_{j,k}$$ and remain in the ideal generated by the $p_iE_{i,j}$. Thus, we can write $\alpha$ of the form
\begin{align*}
\alpha =&\hspace{4pt} p_1E_{1,2}(C_0E_{1,3}E_{1,4}+C_1E_{1,3}p_4 + C_2E_{1,4}p_3 + C_3p_3p_4 + C_4p_3E_{3,4})\\
&+p_1E_{1,3}(C_5E_{1,4}p_2 + C_6p_2p_4+C_7p_2E_{2,4}) + p_1E_{1,4}(C_8p_2p_3 + C_9p_2E_{2,3})\\
&+p_2E_{2,3}(C_{10}E_{2,4}p_1+C_{11}p_1p_4)+C_{12}p_2E_{2,4}p_1p_3+C_{13}p_3E_{3,4}p_1p_2
\end{align*}
where $C_i$ for $0\leq i \leq 13$ are constants. Pushing down under $\hat{\pi}_4$, we obtain $$C_1p_1E_{1,2}E_{1,3} + C_3p_1p_3E_{1,2} + C_6p_1p_2E_{1,3} + C_{11}p_1p_2E_{2,3} = 0.$$ By the nonvanishing results in $R^3(C^3)$ for a very general curve, we deduce that $C_1 =C_3=C_6=C_{11}=0$. Next, we push $\alpha$ down under $\hat{\pi}_3$, to obtain $$C_2p_1E_{1,2}E_{1,4} + C_8p_1p_2E_{1,4} + C_{12}p_1p_2E_{2,4} = 0.$$ From the nonvanishings in $R^3(C^3)$ for a very general curve of genus $g\geq 6$, we deduce that $C_2 = C_8 = C_{12} = 0$. We proceed by pushing down $\alpha$ under $\hat{\pi}_2$, giving
$$C_5p_1E_{1,3}E_{1,4} + C_{10}p_1p_3E_{3,4} + C_{13}p_1p_3E_{3,4} = 0.$$ Again, by the nonvanishing of this class for a very general curve of genus $g\geq 6$ unless $C_{10}+C_{13} = 0$, we must have $C_{10}+C_{13} = 0$. Lastly, pushing $\alpha$ down under $\hat{\pi}_1$, we find that $$
C_0(p_2E_{2,3}E_{2,4}-p_2p_3E_{3,4}) + C_{10}(p_2E_{2,3}E_{2,4}-p_2p_3E_{3,4}) = 0.$$ By the nonvanishing of $Z_3$ for a very general curve of genus $g\geq 6$, we deduce that $C_0 = -C_{10}$. Thus, we have 
$$\alpha = C_0Z_4 + C_4p_1E_{1,2}p_3E_{3,4}+ C_7p_1E_{1,3}p_2E_{2,4} + C_9p_1E_{1,4}p_2E_{2,3}.$$

We know from Theorem \ref{mainthm} that $Z_4$ is nonzero for a very general curve of $g\geq 8$. Moreover, we can find using infinitesimal invariants (see Proposition \ref{infinv}) that the classes $p_1E_{1,2}p_3E_{3,4}$, $p_1E_{1,3}p_2E_{2,4}$ and $C_9p_1E_{1,4}p_2E_{2,3}$ are nonzero in $R^4(C^4)$ for a very general curve of genus $g\geq 8$. However, we do not yet know how to prove that there are no linear relations between these classes. It would thus be interesting to compute the infinitesimal invariant of $Z_4$, and more generally, the infinitesimal invariants of the classes $Z_n$ and $W_n$.

\begin{theorem}[=\ref{prodfps}]\label{infinv}
    The classes $p_1E_{1,2}p_3E_{3,4}$, $p_1E_{1,3}p_2E_{2,4}$ and $p_1E_{1,4}p_2E_{2,3}$ are nonzero in $R^4(C^4)$ for a very general curve $C$ of genus $g\geq 8$.
\end{theorem}

\begin{proof}
    Let $\X_{12}= \mathcal{C}^2\to {\M_g}$, $\X_{34}= \mathcal{C}^2\to {\M_g}$ and $\X=\X_{12}\times \X_{34} = \mathcal{C}^4\to {\M_g}$ be families of self-products of smooth curves of genus $g\geq 8$. Let $\alpha_{12} = p_1E_{12}\in R^2(\X_{12})$, $\alpha_{34} = p_1E_{12}\in R^2(\X_{34})$ and $\alpha = \text{pr}_1^*\alpha_{12} \otimes \text{pr}_2^*\alpha_{34} = p_1E_{12}p_3E_{34} \in R^4(\X)$, where $\text{pr}_i$ for $i=1,2$ denote the projection maps of $\X=\X_{12}\times \X_{34}$ to $\X_{12}$ resp. $\X_{34}$. For $b\in {\M_g}$, denote by $C$ the corresponding fiber of $\mathcal{C}\to {\M_g}$, and let $X_b = C\times C\times C\times C$ be the fiber of $\X$ over $b$.
    
    Taking products of infinitesimal invariants, we obtain $$\delta_4\alpha(b)= \delta_2(\text{pr}_1^*\alpha_{12})(b)\delta_2(\text{pr}_2^*\alpha_{34})(b)\in \text{Gr}_L^4(H^4(X_b,\Omega_{\X}^4|_{X_b})).$$ 

    Let $V = H^0(\Omega_C)$, $T = T_bB$ and $W^* = (\wedge^2V^*\otimes \wedge^2V^*\otimes \wedge^4 T^*)\cap \ol{\nabla}_{3}(H^{3}(\Omega_{X_b})\otimes \Omega_{B,b}^{3}).$ By Theorem \ref{gg}, we obtain $\delta_4\alpha(b)$ as the element of 
 $$\frac{\wedge^2V^*\otimes \wedge^2V^*\otimes \wedge^4 T^*}{W^*}$$ whose dual satisfies $$\delta_4\alpha(b)((\omega \wedge \varphi) \otimes (\hat{\omega} \wedge \hat{\varphi})\otimes (\theta_p\wedge \theta_q\wedge \theta_{r}\wedge \theta_{s}))=$$
 $$A^2\begin{vmatrix}
 \omega'(p)& \varphi'(p) & \hat{\omega}'(p) & \hat{\varphi}'(p)\\
\omega'(q) & \varphi'(q) & \hat{\omega}'(q) & \hat{\varphi}'(q) \\
\omega'(r) & \varphi'(r) & \hat{\omega}'(r) & \hat{\varphi}'(r)\\
\omega'(s) & \varphi'(s) & \hat{\omega}'(s) & \hat{\varphi}'(s)
\end{vmatrix},$$
where $\delta_4\alpha(b)$ is viewed as an element in $(\text{ker}(\wedge^2V\otimes \wedge^2V\otimes \wedge^4 T \to W))^*$ and $A\neq 0$.
 
In order to show nonvanishing of this determinant, it is enough to show that for $g\geq 8$ and distinct general points $p,q,r,s$ on a curve $C$, we can find a differential $$\omega \in H^0(\Omega_C(-p-2q-2r-2s))$$ such that $w'(p)=1$, i.e. that $$h^0(\Omega_C(-p-2q-2r-2s))= h^0(\Omega_C(-2p-2q-2r-2s))+1.$$ Indeed, then we have $w'(p) = 1$ while $w'(q)=w'(r)=w'(s)=0$. Similarly, this would allow us to pick $\varphi$, $\hat{\omega}$, $\hat{\varphi}$ so that our matrix inside the determinant becomes the identity matrix.

By Riemann-Roch, we have $h^0(\Omega_C(-2q-2r-2s))\geq 2$ for $g\geq 8$. Pick two linearly independent sections in $H^0(\Omega_C(2q-2r-2s))$. Removing their common base locus, we obtain a nonconstant map $C\to\pr^1$. Generically over $\pr^1$, the fibers of this map consist of distinct points, which can be taken to be disjoint from the base locus. This shows that, for a generic point $p\in C$, there is a section of $H^0(\Omega_C(-p-2q-2r-2s))$ which vanishes only to order $1$ at $p$. Thus, picking all points $p,q,r,s$ generically, we have $h^0(\Omega_C(-p-2q-2r-2s))= h^0(\Omega_C(-2p-2q-2r-2s))+1,$ and similarly for permutations of $p,q,r,s$ as desired.

Since we can find a vector $(\omega \wedge \varphi) \otimes (\hat{\omega} \wedge \hat{\varphi})\otimes (\theta_p\wedge \theta_q\wedge \theta_{r}\wedge \theta_{s})$ such that the determinant is nonvanishing, we must have $\delta_4\alpha\neq 0$. It follows that $\alpha \neq 0$ for a very general curve of genus $g\geq 8$. By symmetry, the same conclusion holds for the other classes too.
\end{proof}

\bibliographystyle{amsplain}
\bibliography{references}

Lycka~Drakengren\par\nopagebreak
\textsc{Department of Mathematics, ETH Zürich}\par\nopagebreak
\textsc{Rämistrasse 101, 8092 Zürich, Switzerland}\par\nopagebreak
\textit{E-mail address}: \texttt{lycka.drakengren@math.ethz.ch}
\end{document}